\documentclass[a4paper,11pt]{article}
\usepackage[utf8]{inputenc}
\usepackage[english]{babel}
\usepackage{mathtools}
\usepackage{amsmath}
\usepackage{amsthm}
\usepackage{amssymb}
\usepackage{hyperref}
\usepackage{xcolor}
\newtheorem{defi}{Definition}[section]
\newtheorem{thm}[defi]{Theorem}

\newtheorem{prop}[defi]{Proposition}
\newtheorem{cor}[defi]{Corollary}
\newtheorem{rem}[defi]{Remark}

\newtheorem{assumptions}[defi]{Assumption}
\newtheorem{proposition}[defi]{Proposition}
\newcommand{\N}{\mathbb{N}}
\newcommand{\R}{\mathbb{R}}
\newcommand{\C}{\mathbb{C}}
\newcommand{\E}{\mathbb E}

\DeclareMathOperator{\Tr}{Tr}
\DeclareMathOperator{\diag}{diag}
\DeclareMathOperator{\spanop}{span}
\title{Joint moments of characteristic polynomials of random normal matrices with varying exponents}
\author{Sampad Lahiry\footnote{Department of Mathematics, Technical University of Munich. \\ E-mail: \texttt{lahs[at]cit.tum.de}.} \and Thomas Wolfs\footnote{Department of Mathematics, KTH Royal Institute of Technology. \\ E-mail: \texttt{wolfs[at]kth.se}.}} 
\date{}
\begin{document}
\maketitle

\begin{abstract}
We obtain an asymptotic formula for the joint moments $\mathbb E\bigl[\prod_{k=1}^m|\det(a_kI_N-\mathsf M)|^{2\gamma_k}\bigr]$ where $\mathsf M$ is an $N\times N$ random normal matrix, the points $a_1,\dots,a_m\in\mathbb C$ are fixed and pairwise distinct, and the exponents $\gamma_1,\dots,\gamma_m\in\N$ may vary with $N$. The asymptotics are uniform for $(\gamma_1/N,\dots,\gamma_m/N)$ in compact subsets of $[0,\infty)^m$ satisfying certain geometric conditions. In particular, the $\gamma_k$ may remain bounded, grow sublinearly in $N$ or be proportional to $N$, possibly at different rates at different points. Our starting point is an exact identity involving a ratio of unperturbed partition functions, a pairwise interaction term, the leading Taylor coefficients of root functions and the determinant of a Gram matrix of their projections. We derive an asymptotic expansion of the ratio under general admissibility conditions on the potential $V$. To estimate the leading Taylor coefficients and the Gram determinant, we assume that the Laplacian of $V$ is radial in a conformal coordinate locally around each $a_k$. We obtain explicit asymptotic formulas for the complex Ginibre, spherical and truncated unitary ensembles. For macroscopic insertions in the complex Ginibre ensemble, this leads to a free energy expansion beyond the constant term of a Coulomb gas whose droplet has an arbitrary number of holes.
\end{abstract}

\section{Introduction}\label{sec:intro}

The joint moments of characteristic polynomials of random matrices have received much attention in the literature. For exact formulas for averages of products and ratios of characteristic polynomials in the classical ensembles, we refer to Borodin and Strahov \cite{BorodinStrahov06}. For the asymptotics of joint absolute moments with fixed real-valued exponents, also known as Fisher--Hartwig asymptotics, we mention in particular the results for the circular unitary ensemble \cite{Fisher-Hartwig69,Deift-Its-Krasovsky11,ClaeysKrasovsky15}, the Gaussian unitary ensemble \cite{Krasovsky07} and more general unitarily invariant ensembles of Hermitian matrices \cite{BerestyckiWebbWong18}. In the present work, we study joint moments of characteristic polynomials of random normal matrices, allowing the exponents to vary with the matrix size. The motivation is two-fold. For fixed exponents, there is a connection to Gaussian multiplicative chaos, as explained in \cite[Sect. 1.1]{Webb-Wong19}. For exponents growing proportionally to the matrix size, motivation comes from the study of free energy expansions of planar Coulomb gases with point charges, see the exposition in \cite[Sect. 2.1]{Byun-Seo-Yang25}.
\medbreak

We illustrate the general problem with the complex Ginibre ensemble, see \cite{Ginibre65}. Let $\mathsf G$ be an $N\times N$ matrix whose entries are independent complex Gaussian random variables with density $Ne^{-N|z|^2}$ with respect to normalized area measure $dA(z)=d(\Re z)d(\Im z)/\pi$. For fixed pairwise distinct points $a_1,\dots,a_m\in\C$, we seek a single asymptotic formula for
\begin{equation}\label{eq:intro-ginibre-joint-moment}
    \E\left[\prod_{k=1}^m|\det(a_kI_N-\mathsf G)|^{2\gamma_k}\right],
\end{equation}
as $N\to\infty$, that allows the exponents $\gamma_k$ to grow at different rates. To see why one might expect such a formula, consider the one-point moment
\begin{equation}\label{eq:intro-ginibre-moment}
    \E[|\det(aI_N-\mathsf G)|^{2\gamma}], \qquad |a|<1.
\end{equation}
For fixed $\gamma\in\C$ with $\Re\gamma>-1$, Webb and Wong \cite{Webb-Wong19} determined the asymptotics of \eqref{eq:intro-ginibre-moment}. Byun, Seo and Yang \cite{Byun-Seo-Yang25} considered $\gamma=cN$ with $c>0$ fixed. They observed in \cite[Rem.~2.8]{Byun-Seo-Yang25} that in both regimes, under the assumption that $|a|+\sqrt c<\sqrt{1+c}$, the moment is asymptotic to
\[
    \frac{G(N+\gamma+1)}{G(N+1)G(\gamma+1)} \frac{e^{N\gamma|a|^2}}{N^{N\gamma}},
\]
where $G$ is the Barnes $G$-function. The latter is defined by $G(n)=\prod_{j=0}^{n-2}j!$ for $n\geq2$, see \cite[Eqs.~(5.17.1)--(5.17.2)]{DLMF}. For fixed real $\gamma>-1$, Byun \cite[Rem.~8]{Byun25} proved that the relative error in this formula is $O(N^{-L})$ for every $L>0$ and predicted that the formula should extend to varying $\gamma$.
\medbreak

One of our results shows that, when the exponents $\gamma_k$ are nonnegative integers, Byun's prediction indeed holds and even extends to the joint moments (Theorem~\ref{thm:gue-free-energy}). In the same joint moment some of the $\gamma_k$ may remain bounded (microscopic), others may tend to infinity sublinearly in $N$ and others may be proportional to $N$ (macroscopic); the relative error is exponentially small, uniformly for $(\gamma_1/N,\dots,\gamma_m/N)$ in any compact subset of $[0,\infty)^m$ satisfying a geometric condition.
\medbreak

For bounded nonnegative real intensities, Bourgade, Dubach, Hartung and Keles \cite[Thm.~1.1 and~1.2]{Bourgade-Dubach-Hartung-Keles25} proved an earlier conjecture of Webb and Wong \cite{Webb-Wong19} on the Fisher--Hartwig asymptotics of \eqref{eq:intro-ginibre-joint-moment}. In their result, the points may vary in the open unit disc provided their distances from one another and from the unit circle exceed $N^{-1/2+\kappa}$ for some fixed $\kappa>0$. Their proof uses Ward identities, see also \cite{Ameur-Hedenmalm-Makarov15}, and applies to a broad class of random normal matrices besides the complex Ginibre ensemble. For two merging bulk points at distance of order $N^{-1/2}$ and its connection to Painlevé transcendents, see \cite{Deano-Simm22}.
\medbreak

In \eqref{eq:intro-ginibre-joint-moment}, we may replace $\mathsf G$ by a random normal matrix with the same joint eigenvalue distribution. More generally, we consider $N\times N$ random normal matrices $\mathsf M$ with unitarily invariant law proportional to $e^{-M\Tr V(\mathsf{M})}d\mathsf{M}$ where $M>0$ and $V:\C\to\R\cup\{\infty\}$ is called the external potential. The positive normalization constant $Z_{M,N}^V$ that makes this into a probability density is called the partition function. Its logarithm is often called the free energy. Denoting the expectation with respect to this law by $\E_{M,N}^V$, we have
\begin{equation}\label{eq:normal-matrix-moment}
    \E_{M,N}^V\left[\prod_{k=1}^m|\det(a_kI_N-\mathsf M)|^{2\gamma_k}\right] =\frac{Z_{M,N}^{V,\gamma}}{Z_{M,N}^V},
\end{equation}
where
\begin{equation}\label{eq:general-partition}
    Z_{M,N}^{V,\gamma} =\frac{1}{N!}\int_{\C^N}|\Delta_N(z)|^2 \prod_{i=1}^N\left(e^{-MV(z_i)}\prod_{k=1}^m|z_i-a_k|^{2\gamma_k}\right) \prod_{i=1}^N dA(z_i),
\end{equation}
is a perturbed partition function, which we assume to be finite, and $\Delta_N(z)=\prod_{i<j}(z_j-z_i)$ is a Vandermonde determinant. Evidently, $Z_{M,N}^V=Z_{M,N}^{V,0}$. Taking $M=N$ and $V(z)=|z|^2$ in \eqref{eq:normal-matrix-moment} recovers \eqref{eq:intro-ginibre-joint-moment}.
\medbreak

We may also interpret \eqref{eq:general-partition} as the partition function of a Coulomb gas at inverse temperature $\beta=2$ in the external potential
\[
    Q(z)=V(z)-\frac{2}{M}\sum_{k=1}^m\gamma_k\log|z-a_k|.
\]
The logarithm of the joint moment in \eqref{eq:normal-matrix-moment} can then be interpreted as the change in the free energy due to the insertions at $a_1,\dots,a_m$. For $M=N$, the intensities enter the external potential only through the ratios $\gamma_k/N$. This motivates the following scaling.

\begin{assumptions}\label{ass:charge-growth}
Fix $m\geq1$, pairwise distinct points $a_1,\dots,a_m\in\C$ and a compact set $K\subset[0,\infty)^m$. We consider $\gamma\in\N^m$ such that
\[
    c=\frac{\gamma}{N}\in K.
\]
We write $|\gamma|=\sum_{k=1}^m\gamma_k$ and $|c|=\sum_{k=1}^m c_k$, suppressing the dependence of $\gamma$ and $c$ on $N$.
\end{assumptions}

In our asymptotic results, we also impose certain geometric conditions on every $c\in K$. To formulate the geometric conditions, we recall some notions from logarithmic potential theory. For $\tau>0$, let $\mu_\tau$ be the equilibrium measure in the external potential $V/\tau$, i.e., the probability measure on $\C$ that minimizes
\[
    I_\tau(\mu) =\iint_{\C^2}\log\frac1{|z-w|}d\mu(z)d\mu(w) +\frac1\tau\int_{\C}V\,d\mu,
\]
whenever it exists \cite{Saff-Totik97}. The droplet is $S_\tau=\operatorname{supp}\mu_\tau$.

For the Ginibre unitary ensemble (GinUE), we have $V(z)=|z|^2$ and $S_\tau=\bar D(0,\sqrt\tau)$. The condition $|a|+\sqrt c<\sqrt{1+c}$ encountered in the one-point problem means precisely that the closed disc $\bar D(a,\sqrt c)$ is contained in the interior of $S_{1+c}$. For the joint moments, the natural generalization will be to require that the closed discs $\bar D(a_k,\sqrt{c_k})$ be pairwise disjoint and contained in the interior of $S_{1+|c|}$ for every $c\in K$. In the presence of the insertions, the droplet is exactly $S_{1+|c|}\setminus\bigcup_{k=1}^m D(a_k,\sqrt{c_k})$, see \cite{Balogh-Harnad09}. Thus each $c_k>0$ gives rise to one hole.
\medbreak

We recall the prediction of Wiegmann and Zabrodin \cite{Zabrodin-Wiegmann06} concerning the constant term in the free energy expansion of a Coulomb gas at inverse temperature $\beta=2$, see also \cite[Sect.~1.2 and Rem.~2.3]{Byun-Seo-Yang25}. For a sufficiently regular external potential $V$ with a connected droplet $S_1$, one expects that, in the normalization of \eqref{eq:general-partition},
\begin{equation}\label{eq:bg-free-energy}
    \begin{aligned}
        \log Z^V_{N,N} ={}&-I_1(\mu_1) N^2-\frac12 N\log N +\left(\frac12\log(2\pi)-\frac12\int\log\Delta V\,d\mu_1\right)N\\
        &-\frac{\chi}{12}\log N+\mathcal{C}_{V}+o(1),
    \end{aligned}
\end{equation}
where $\Delta=\tfrac14(\partial_x^2+\partial_y^2)$ is the Laplacian and $\chi$ is the Euler characteristic of $S_1$. Whenever $\Delta V=1$ in a neighborhood of $S_1$, the predicted constant term takes the form
\[
    \mathcal{C}_{V}=\chi\zeta'(-1) -\frac12\log\det\nolimits_{\zeta}\Delta_{\C\setminus S_1},
\]
where $\zeta$ is the Riemann zeta function and $\det_{\zeta}$ denotes the regularized determinant of the Dirichlet Laplacian.

The expansion \eqref{eq:bg-free-energy} through order $N$ was established in considerable generality by Lebl\'e and Serfaty \cite[Cor.~1.1]{Leble-Serfaty17}, see also \cite{Sandier-Serfaty15,Serfaty23}. Bauerschmidt, Bourgade, Nikula and Yau \cite[Thm.~1.1]{Bauerschmidt-Bourgade-Nikula-Yau19} obtained an error estimate of order $N^{1-\kappa}$ for some $\kappa>0$. Considerably less is known about the terms of order $\log N$ and $1$.

For a class of radially symmetric external potential with a disc or an annulus as droplet, the expansion \eqref{eq:bg-free-energy} was obtained by Byun, Kang and Seo \cite[Thm.~1.1(i) and~1.2(i)]{Byun-Kang-Seo23}. For disconnected droplets an additional oscillatory term of order one may occur \cite{Ameur-Charlier-Cronvall26,Byun25}. For the Ginibre ensemble with one macroscopic insertion the expansion was obtained by Byun, Seo and Yang \cite[Thm.~2.2]{Byun-Seo-Yang25}. Recently, Byun, Yang and Yoo \cite[Thm.~2.2]{Byun-Yang-Yoo26} extended the latter result to the elliptic Ginibre ensemble with an insertion on the real axis, in the simply and doubly connected regimes.
\medbreak

Byun, Hedenmalm, Wennman and Yoo have informed us that they have proven the Wiegmann--Zabrodin prediction for general external potentials with simply connected droplets under suitable regularity assumptions. According to the authors, their method also extends to multiply connected droplets once the free energy expansion is known for a single droplet of the same connectivity. For each $m\geq1$, our results on GinUE with $m$ macroscopic insertions yield such an expansion for a family of $(m+1)$-connected droplets (Theorem~\ref{thm:ginue-free-energy}). This result therefore enables the authors to extend their proof to multiply connected droplets, as will be detailed in their forthcoming work \cite{Byun-Hedenmalm-Wennman-Yoo}.
\medbreak

Our approach to the asymptotic analysis of the joint moments \eqref{eq:normal-matrix-moment} is based on an exact identity of Akemann and Vernizzi \cite[Eq.~(2.11)]{Akemann-Vernizzi03} which, for $\gamma_1=\cdots=\gamma_m=1$, expresses them in terms of unperturbed partition functions and a determinant of evaluations of the reproducing kernel for the unperturbed weight. Earlier approaches to the one-point problem for GinUE \cite{Webb-Wong19,Byun-Seo-Yang25} rely on the asymptotics of the planar orthogonal polynomials for the perturbed weight. Such asymptotics have been obtained by Riemann--Hilbert techniques for fixed intensities \cite{Lee-Yang17,Lee-Yang23}, for one macroscopic insertion \cite{Balogh-Bertola-Lee-McLaughlin15} and for two symmetric macroscopic insertions \cite{Kieburg-Kuijlaars-Lahiry25}.

Rougerie \cite{Rougerie25} recently used this exact identity to study a related problem in which each hole is created by a group of distinct unit charges. The difficulty in considering non-unit multiplicities $\gamma_k$ as in \eqref{eq:normal-matrix-moment} is that letting $\gamma_k$ insertion points coalesce at $a_k$ introduces derivatives of the reproducing kernel of orders $0,\dots,\gamma_k-1$.

The main idea of this work is to rewrite the resulting determinant in terms of the root functions introduced by Hedenmalm and Wennman \cite{Hedenmalm-Wennman20}. These are extremal functions in a weighted Bergman space with a prescribed order of vanishing at a given point. Our exact identity expresses the joint moment \eqref{eq:normal-matrix-moment} as the product of a ratio of unperturbed partition functions, an explicit interaction term between the insertion points, the leading Taylor coefficient of the root functions of order $s$ at $a_k$ for $s=0,\dots,\gamma_k-1$ and $k=1,\dots,m$, and a Gram determinant involving projections of those root functions.
\medbreak

The results of Hedenmalm and Wennman \cite{Hedenmalm-Wennman21,Hedenmalm-Wennman24} on planar orthogonal polynomials allow us to expand the ratio of the unperturbed partition functions, even when they do not yield expansions of the individual partition functions. Hedenmalm and Wennman \cite[Thm.~1.6.2]{Hedenmalm-Wennman20} also obtained asymptotic expansions of root functions to arbitrary order for a general class of external potentials, uniformly for $s/N$ in an admissible compact subinterval of $(0,\infty)$. However, in our setting we need estimates down to $s=0$, even for microscopic insertions. The difficulty is that, for a bulk point $a_k$, the hole around $a_k$ shrinks to a point as $s/N\to0$.

We obtain the required uniformity under a local assumption on the Laplacian of $V$. Namely, we assume that there are conformal coordinates $z=\psi_k(w)$, with $\psi_k(0)=a_k$, in which $\Delta(V\circ\psi_k)$ is positive and radial. We further require that, for every $c\in K$, the images under $\psi_k$ of suitable discs centered at the origin be pairwise disjoint and contained in $S_{1+|c|}$, and that the mass around $a_k$ with respect to $\Delta V\,dA$ exceeds $c_k$ by a uniform positive amount. The local radiality condition holds in particular for (locally) Hele-Shaw potentials and for the three classical ensembles considered below. For the three classical ensembles, the unperturbed partition functions and the root functions are explicit. We obtain the latter through monomial expansions in terms of the classical Charlier, Kravchuk and Meixner polynomials.
\medbreak

The results for GinUE have natural analogues in spherical and hyperbolic geometry. The corresponding random matrix ensembles are the spherical unitary ensemble (SrUE) and the truncated unitary ensemble (TrUE), respectively, see \cite[Sect.~2.2--2.3]{Forrester16} and \cite[Sect.~2.5--2.6]{Byun-Forrester25}. The role of the Euclidean discs is played by spherical caps and hyperbolic discs.

The eigenvalues of SrUE have the same joint distribution as those of $\mathsf{A}^{-1}\mathsf{B}$, where $\mathsf{A}$ and $\mathsf{B}$ are independent $N\times N$ complex Ginibre matrices \cite{Krishnapur09}. Due to the slow decay at infinity of the associated external potential, the joint moments for SrUE diverges whenever $|\gamma|\geq1$. We therefore replace each factor $|z_j-a_k|^2$ in \eqref{eq:normal-matrix-moment} by
\[
    d_{\mathrm{ch}}(z_j,a_k)^2= \frac{|z_j-a_k|^2}{(1+|a_k|^2)(1+|z_j|^2)},
\]
where $d_{\mathrm{ch}}$ denotes the chordal distance on the Riemann sphere of radius $1/2$. In terms of these chordal distances and by adapting the techniques of \cite{Bourgade-Dubach-Hartung-Keles25} to the spherical ensemble, Keles and Lambert \cite{KelesLambert26} recently established analogous Fisher--Hartwig asymptotics as \cite[Thm.~1.2]{Bourgade-Dubach-Hartung-Keles25} for the spherical ensemble, additionally allowing the exponents $\gamma_k$ to grow with $N^{\epsilon}$ for sufficiently small $\epsilon>0$. 

The eigenvalues of TrUE have the same joint distribution as those of $\mathsf T$, where $\mathsf T$ is the upper left $N\times N$ block of a Haar-distributed unitary matrix of size $(1+t)N$, with $tN>0$ \cite[Eq.~(16)]{Zyczkowski-Sommers00}.
\medbreak

The remainder of the paper is organized as follows. In Section~\ref{sec:main}, we state our main results. We derive the exact identity in Section~\ref{sec:exact}, uniform estimates for the root functions in Section~\ref{sec:root-asymptotics} and the asymptotics of ratios of unperturbed partition functions in Section~\ref{sec:op-asymptotics}. Section~\ref{sec:examples} is devoted to the three classical ensembles.

\section{Main results}\label{sec:main}

\subsection{General potentials}

Let $\N=\{0,1,2,\dots\}$ and $\N_0=\N\setminus\{0\}$. Unless stated otherwise, $V$ is finite and continuous on $\C$. We write
\[
    \tau_V=\liminf_{|z|\to\infty}\frac{V(z)}{\log|z|^2}.
\]
For $M>0$, we introduce the space of entire functions
\begin{equation}\label{eq:general-entire-space}
    \mathcal A_{M,V}^2 =\bigl\{f:\C\to\C\text{ entire}:\|f\|_{M,V}<\infty\bigr\},
\end{equation}
with inner product and norm
\begin{equation}\label{eq:general-inner-product}
    \langle f,g\rangle_{M,V} =\int_{\C}\overline{f(z)}g(z)e^{-MV(z)}dA(z), \qquad \|f\|_{M,V}^2=\langle f,f\rangle_{M,V}.
\end{equation}

For $V(z)=|z|^2$, this is the classical Bargmann--Fock space. In general, point evaluations on the Hilbert space $\mathcal A_{M,V}^2$ are locally bounded, see \cite[Sect.~1.2]{Hedenmalm-Wennman20}. By Cauchy's integral formula, each Taylor coefficient at $a\in\C$ defines a continuous linear functional. Thus for each $s\in\N$, 
\begin{equation}\label{eq:entire-vanishing-space}
    \mathcal A_{M,V,a,s}^2 =\bigl\{f\in\mathcal A_{M,V}^2:f(z)=O((z-a)^{s+1}),\ z\to a\bigr\},
\end{equation}
defines a closed subspace of $\mathcal A_{M,V}^2$. Evidently, $\mathcal A_{M,V,a,-1}^2=\mathcal A_{M,V}^2$.
\medbreak

Following Hedenmalm and Wennman \cite[Sect.~1.2]{Hedenmalm-Wennman20}, a root function is now defined as follows.

\begin{defi}\label{def:general-root-function}
Let $a\in\C$ and $s\in\N$ be such that $\mathcal A_{M,V,a,s-1}^2\neq\{0\}$. The root function $\mathrm{k}_{M,a,s}^V$ of order $s$ at $a$ is the unique solution of
\begin{equation}\label{eq:general-root-maximization}
    \max\bigl\{\Re f^{(s)}(a):f\in\mathcal A_{M,V,a,s-1}^2, \quad\|f\|_{M,V}\leq1\bigr\}.
\end{equation}
\end{defi}

The maximum in \eqref{eq:general-root-maximization} is positive and attained by a unique function. We write the maximum as $s!/\sqrt{h_{M,a,s}}$, so that
\[
    \mathrm{k}_{M,a,s}^V(z) =\frac{(z-a)^s}{\sqrt{h_{M,a,s}}} +O((z-a)^{s+1}),\qquad z\to a.
\]
Equivalently, we can define
\begin{equation}\label{eq:entire-root-minimization}
    h_{M,a,s}=\min\bigl\{\|f\|_{M,V}^2 : f\in\mathcal A_{M,V,a,s-1}^2,\quad f^{(s)}(a)=s!\bigr\},
\end{equation}
with unique minimizer $\sqrt{h_{M,a,s}}\,\mathrm{k}_{M,a,s}^V$, see Proposition~\ref{prop:general-root-minimization}.
\medbreak

Let $\mathcal P_d$ denote the space of polynomials of degree at most $d$. For $d\in\N_0$ with $\mathcal P_{d-1}\subset\mathcal A_{M,V}^2$, let $\pi_d$ be the orthogonal projection onto $\mathcal P_{d-1}$. Imposing vanishing at $a_k$ of order $\gamma_k$ for $k=1,\dots,m$ defines a subspace of codimension $|\gamma|$ in $\mathcal P_{N+|\gamma|-1}$. To encode this we form a $|\gamma|\times|\gamma|$ Gram matrix $\mathcal G_{M,N}^{V,\gamma}$ of projected root functions. Its $(k,l)$-block has entries
\begin{equation}\label{eq:projected-root-gram-matrix}
    (\mathcal G_{M,N}^{V,\gamma}[k,l])_{s,t} =\langle\pi_{N+|\gamma|}\mathrm{k}_{M,a_k,s}^V, \pi_{N+|\gamma|}\mathrm{k}_{M,a_l,t}^V\rangle_{M,V},
\end{equation}
where $1\leq k,l\leq m$, $0\leq s<\gamma_k$ and $0\leq t<\gamma_l$.

\begin{thm}\label{thm:exact-identity}
Let $M>0$, $N\in\N_0$, and let $a_1,\dots,a_m\in\C$ be pairwise distinct. Suppose that $\gamma\in\N^m$ and $\mathcal P_{N+|\gamma|-1}\subset\mathcal A_{M,V}^2$. Then
\begin{equation}\label{eq:main-exact-identity}
        \E_{M,N}^V\Bigl[\prod_{k=1}^m |\det(a_kI_N-\mathsf M)|^{2\gamma_k}\Bigr] =\frac{Z_{M,N+|\gamma|}^V}{Z_{M,N}^V} \prod_{k<l}|a_k-a_l|^{-2\gamma_k\gamma_l} \frac{\det\mathcal G_{M,N}^{V,\gamma}} {\prod_{k=1}^m\prod_{s=0}^{\gamma_k-1}h_{M,a_k,s}}.
\end{equation}
\end{thm}
\begin{proof}
See Section~\ref{sec:exact-identity}.
\end{proof}
\medbreak

The ratio of unperturbed partition functions in \eqref{eq:main-exact-identity} is explicit for GinUE, SrUE and TrUE. For general potentials, we take $M=N$ and use the asymptotics of planar orthogonal polynomials due to Hedenmalm and Wennman \cite{Hedenmalm-Wennman21,Hedenmalm-Wennman24} to expand $Z_{N,N+|\gamma|}^V/Z_{N,N}^V$. These asymptotics alone do not in general yield expansions of the individual partition functions.

\begin{thm}\label{thm:unperturbed-ratio}
Let $V\in C^2(\C)$ and $1<\tau_+<\tau_V$. Suppose that for every $\tau\in[1,\tau_+]$ the droplet $S_\tau$ is connected and coincides with the contact set $\{\widehat V_\tau=V\}$ in \eqref{eq:obstacle}. Assume that its outer boundary $\Gamma_\tau$ is a real-analytic Jordan curve and that $V$ is real-analytic and strictly subharmonic in a neighborhood of $\Gamma_\tau$. Then, as $N\to\infty$, uniformly for $\gamma\in\N^m$ with $1+|c|\leq\tau_+$, we have
\[
  \log\frac{Z^V_{N,N+|\gamma|}}{Z^V_{N,N}} =N^2\mathcal A(1+|c|)+N\mathcal B(1+|c|)-\frac{|\gamma|}2\log N +\mathcal C(1+|c|)+o(1),
\]
where $\mathcal C$ is defined in \eqref{eq:C} and
\[
  \mathcal A(t)=I_1(\mu_1)-t^2 I_t(\mu_t),\qquad \mathcal B(t)=\frac{t-1}{2}\log(2\pi) -\frac12\int_{S_t\setminus S_1}\Delta V\log\Delta V\,dA.
\]
\end{thm}
\begin{proof}
See Proposition~\ref{prop:unpt} with $n=|\gamma|$.
\end{proof}

It is instructive to compare Theorem~\ref{thm:unperturbed-ratio} with the Wiegmann--Zabrodin prediction \eqref{eq:bg-free-energy}. Set $t=1+|c|$ and note that
\[
    Z_{N,N+|\gamma|}^V=Z_{Nt,Nt}^{V/t}.
\]
Suppose that $S_1$ and $S_t$ have the same Euler characteristic $\chi$. If \eqref{eq:bg-free-energy} holds for both partition functions, we recover the above expressions for $\mathcal A(t)$ and $\mathcal B(t)$ and obtain
\[
    \mathcal C(t)=\mathcal C_{V/t}-\mathcal C_V-\frac{\chi}{12}\log t.
\]
\medbreak

Let $a_1,\dots,a_m$, $\gamma$ and $K$ be as in Assumption~\ref{ass:charge-growth}. The estimates for $h_{N,a_k,s}$ and $\det\mathcal G_{N,N}^{V,\gamma}$ do not require the admissibility conditions of Theorem~\ref{thm:unperturbed-ratio}. Besides a growth condition at infinity, we require that $\Delta(V\circ\psi_k)$ be radial in conformal coordinates $z=\psi_k(w)$ with $\psi_k(0)=a_k$. The images of suitable discs centered at $0$ must be pairwise disjoint, lie in $S_{1+|c|}$ and have mass at least $c_k+\eta$ with respect to $\Delta V\,dA$ for some $\eta>0$ independent of $c\in K$.

\begin{assumptions}\label{ass:mass-condition}
Assume the following.
\begin{enumerate}
\renewcommand{\labelenumi}{(\roman{enumi})}
    \item We have
    \begin{equation}\label{eq:mass-confinement}
        1+\max_{c\in K}|c|<\tau_V.
    \end{equation}
    \item For each $1\leq k\leq m$, there are $R_k>0$, a conformal map $\psi_k:D(0,R_k)\to U_k$ with $\psi_k(0)=a_k$, and a continuous function $q_k:[0,R_k^2]\to(0,\infty)$ such that $V\in C^2(U_k)$ and
    \begin{equation}\label{eq:mass-radial}
        \Delta(V\circ\psi_k)(w)=q_k(|w|^2),\qquad |w|<R_k.
    \end{equation}
    \item There is $\eta>0$ such that, for every $c\in K$, there are radii $0<R_{k,c}<R_k$ for which the domains $U_{k,c}=\psi_k(D(0,R_{k,c}))$, $1\leq k\leq m$, are pairwise disjoint, satisfy
    \begin{equation}\label{eq:mass-margin}
        \int_{U_{k,c}}\Delta V(z)dA(z) \geq c_k+\eta,
    \end{equation}
    and
    \begin{equation}\label{eq:mass-bulk}
        \bigcup_{k=1}^m U_{k,c}\subset S_{1+|c|}.
    \end{equation}
\end{enumerate}
\end{assumptions}

By \eqref{eq:mass-radial}, $V\circ\psi_k$ differs from a radial function by a harmonic function. Proposition~\ref{prop:mass-decomposition} gives the unique decomposition
\begin{equation*}
    V(\psi_k(w))=V(a_k)+v_k(|w|^2)+2\Re g_k(w), \qquad |w|<R_k,
\end{equation*}
where $v_k\in C^1([0,R_k^2])$ is real-valued, $g_k$ is holomorphic on $D(0,R_k)$ and $v_k(0)=g_k(0)=0$.
\medbreak

For (locally) Hele-Shaw potentials, the conditions in Assumption~\ref{ass:mass-condition} have a simple geometric interpretation.

\begin{prop}\label{prop:hele-shaw-mass-condition}
Let $a_1,\dots,a_m$ and $K$ be as in Assumption~\ref{ass:charge-growth}. Assume that $V$ satisfies $1+\max_{c\in K}|c|<\tau_V$ and that $V\in C^2(U)$ with $\Delta V=\sigma>0$ on an open set $U\subset\C$. Suppose that there exists $\eta>0$ such that, for every $c\in K$, the discs $D\!\Big(a_k,\sqrt{\frac{c_k+\eta}{\sigma}}\Big)$, $1\leq k\leq m$, are pairwise disjoint and contained in $S_{1+|c|}\cap U$. Then Assumption~\ref{ass:mass-condition} holds.
\end{prop}
\begin{proof}
See Section~\ref{sec:mass-condition}.
\end{proof}
\medbreak

Under Assumption~\ref{ass:mass-condition}, the root functions in \eqref{eq:projected-root-gram-matrix} concentrate in disjoint domains around the $a_k$, and the projection $\pi_{N+|\gamma|}$ changes each of them by an exponentially small amount in norm. This yields the following estimate for the Gram determinant.

\begin{thm}\label{thm:gram-localization}
Under Assumption~\ref{ass:mass-condition}, there exist $C,\kappa>0$ and $N_0\in\N_0$ such that, for every $N\geq N_0$ and every $\gamma\in\N^m$ with $\gamma/N\in K$,
\[
    |\log\det\mathcal G_{N,N}^{V,\gamma}| \leq C e^{-\kappa N}.
\]
\end{thm}
\begin{proof}
See Proposition~\ref{prop:mass-localization}.
\end{proof}

Replacing $\C$ by $U_k$ in \eqref{eq:entire-root-minimization} gives the local minimum $\mathfrak h^{V,\psi}_{N,a_k,s}$ in \eqref{eq:conformal-B}, see Proposition~\ref{prop:mass-lower-bound}. The result below shows that the relative error induced by this replacement is exponentially small.

\begin{thm}\label{thm:conformal-log-norm}
Under Assumption~\ref{ass:mass-condition}, for $1\leq k\leq m$ and $s\in\N$, define
\begin{equation}\label{eq:conformal-B}
    \mathfrak h^{V,\psi}_{N,a_k,s} =|\psi_k'(0)|^{2(s+1)}e^{-NV(a_k)} \int_0^{R_k^2}x^se^{-Nv_k(x)}dx.
\end{equation}
There exist $C,\kappa>0$ and $N_0\in\N_0$, depending only on the data in Assumption~\ref{ass:mass-condition}, such that, for every $N\geq N_0$, every $\gamma\in\N^m$ with $c=\gamma/N\in K$, and all $1\leq k\leq m$ and $0\leq s<\gamma_k$,
\begin{equation}\label{eq:conformal-log-norm}
    0\leq\log\frac{h_{N,a_k,s}}{\mathfrak h^{V,\psi}_{N,a_k,s}} \leq Ce^{-\kappa N}.
\end{equation}
\end{thm}
\begin{proof}
See Section~\ref{sec:mass-condition}.
\end{proof}

Under the hypotheses of Proposition~\ref{prop:general-root-norm}, the root function asymptotics of Hedenmalm and Wennman \cite[Thm.~1.6.2]{Hedenmalm-Wennman20} give an expansion of $\log h_{N,a_k,s}$ for $s/N$ in a compact subinterval of $(0,\infty)$. Under Assumption~\ref{ass:mass-condition}, \eqref{eq:conformal-log-norm} holds uniformly over the full range $0\leq s<\gamma_k$ needed in \eqref{eq:main-exact-identity}.

\medbreak

Combining the preceding estimates with \eqref{eq:main-exact-identity} gives the following asymptotic formula for the joint moment.

\begin{thm}\label{thm:conformal-free-energy}
Suppose that Assumption~\ref{ass:mass-condition} holds and that the expansion of the unperturbed ratio in Theorem~\ref{thm:unperturbed-ratio} is valid uniformly for $\gamma/N\in K$. Then, as $N\to\infty$, uniformly for $\gamma\in\N^m$ with $c=\gamma/N\in K$, we have
\begin{equation}\label{eq:conformal-characteristic-moment}
    \begin{aligned}
        \log \E_{N,N}^V\Bigl[\prod_{k=1}^m |\det(a_kI_N-\mathsf{M})|^{2\gamma_k}\Bigr] &=N^2\mathcal A(1+|c|)+N\mathcal B(1+|c|)-\frac{|\gamma|}2\log N +\mathcal C(1+|c|) \\
        & -2\sum_{k<l}\gamma_k\gamma_l\log |a_k-a_l| -\sum_{k=1}^m\sum_{s=0}^{\gamma_k-1} \log \mathfrak h^{V,\psi}_{N,a_k,s} +o(1).
    \end{aligned}
\end{equation}
\end{thm}
\begin{proof}
See Section~\ref{sec:mass-condition}.
\end{proof}

For $q_k\in C^\infty([0,R_k^2))$, Proposition~\ref{prop:conformal-norm-expansion} gives the expansion of each $\sum_{s=0}^{\gamma_k-1}\log \mathfrak h^{V,\psi}_{N,a_k,s}$ in \eqref{eq:conformal-characteristic-moment} for bounded $\gamma_k$ and for $\gamma_k=Nc_k$ with $c_k>0$ fixed. Both regimes may occur in the same joint moment. For $\gamma_k\to\infty$ with $\gamma_k=o(N)$, we leave the sum at $a_k$ unexpanded.
\medbreak

Theorem~\ref{thm:conformal-free-energy} proves Fisher--Hartwig asymptotics for bounded integer intensities at fixed distinct points in the interior of $S_1$, see Corollary~\ref{cor:bounded-integer-moments}. Under the common hypotheses, taking $f=0$ and exponents $2\gamma_k$ in the formula of Bourgade, Dubach, Hartung and Keles \cite[Thm.~1.1 and Sect.~1.4]{Bourgade-Dubach-Hartung-Keles25} gives the same expansion. Their theorem allows bounded nonnegative real exponents, suitably separated bulk points that may vary with $N$, and assumes that the droplet is simply connected. No local radiality at the insertion points is imposed.

We expect that the estimate in Theorem~\ref{thm:gram-localization} remains valid under more general geometric conditions, without the local radiality assumption \eqref{eq:mass-radial}. A major difficulty in extending our results to general potentials lies in obtaining the asymptotics of $h_{N,a_k,s}$ uniformly down to $s=0$. It would be interesting to address this problem in the future.

\subsection{GinUE}

We return to the joint moment \eqref{eq:intro-ginibre-joint-moment}. For $V(z)=|z|^2$, we write
\[
    Z_N^{\mathrm{Gin},\gamma}=Z_{N,N}^{V,\gamma}, \qquad Z_N^{\mathrm{Gin}}=Z_{N,N}^V.
\]
By angular orthogonality, the unperturbed partition function is given by
\begin{equation}\label{eq:ginue-unperturbed-partition}
    Z_N^{\mathrm{Gin}} =\frac{G(N+1)}{N^{N(N+1)/2}}.
\end{equation}
Since $\Delta V=1$ and $S_\tau=\bar D(0,\sqrt{\tau})$, the geometric conditions in Proposition~\ref{prop:hele-shaw-mass-condition} are equivalent, by compactness of $K$, to \eqref{eq:gue-disc-conditions}.

\begin{thm}\label{thm:gue-free-energy}
Let $a_1,\dots,a_m$ and $K$ be as in Assumption~\ref{ass:charge-growth}. Suppose that, for every $c\in K$,
\begin{equation}\label{eq:gue-disc-conditions}
    \bar D(a_k,\sqrt{c_k}) \cap\bar D(a_l,\sqrt{c_l})=\varnothing, \qquad k\neq l, \qquad \bigcup_{k=1}^m\bar D(a_k,\sqrt{c_k}) \subset D(0,\sqrt{1+|c|}).
\end{equation}
There exist $C_K,\kappa_K>0$ and $N_K\in\N_0$ such that, for every $N\geq N_K$ and every $\gamma\in\N^m$ with $c=\gamma/N\in K$,
\begin{equation}\label{eq:gue-microscopic-free-energy}
    \begin{aligned}
        \E\Bigl[\prod_{k=1}^m \bigl|\det(a_k I_N-\mathsf{G})\bigr|^{2\gamma_k}\Bigr] ={} &\frac{G(N+|\gamma|+1)} {G(N+1)\prod_{k=1}^mG(\gamma_k+1)} \frac{e^{N\sum_{k=1}^m\gamma_k|a_k|^2}}{N^{N|\gamma|+\sum_{k<l}\gamma_k\gamma_l}}\\
        &\times\prod_{k<l}|a_k-a_l|^{-2\gamma_k\gamma_l} \bigl(1+\vartheta_N(c)\bigr),
    \end{aligned}
\end{equation}
where $|\vartheta_N(c)|\leq C_K e^{-\kappa_K N}$.
\end{thm}
\begin{proof}
See Section~\ref{sec:ginue}.
\end{proof}

\begin{rem}\label{rem:gue-free-energy}
    For pairwise distinct points $a_1,\dots,a_m\in D(0,1)$, condition~\eqref{eq:gue-disc-conditions} holds for every $c\in[0,\delta]^m$ if $\delta>0$ is sufficiently small. Thus \eqref{eq:gue-microscopic-free-energy} applies if all $\gamma_k=o(N)$ as $N\to\infty$. If \eqref{eq:gue-disc-conditions} holds and all $c_k>0$, the droplet for $Q(z)=|z|^2-2\sum_{k=1}^m c_k\log|z-a_k|$ is $S_{1+|c|}\setminus\bigcup_{k=1}^m D(a_k,\sqrt{c_k})$, see \cite{Balogh-Harnad09}. It is therefore $(m+1)$-connected.
\end{rem}

By \eqref{eq:normal-matrix-moment} and \eqref{eq:ginue-unperturbed-partition}, Theorem~\ref{thm:gue-free-energy} gives
\begin{equation}\label{eq:gue-ins-part-fun}
    \begin{aligned}
        Z_N^{\mathrm{Gin},\gamma} =\frac{G(N+|\gamma|+1)} {\prod_{k=1}^m G(\gamma_k+1)} \frac{e^{N\sum_{k=1}^m\gamma_k|a_k|^2}} {N^{N(N+1)/2+N|\gamma|+\sum_{k<l}\gamma_k\gamma_l}} \prod_{k<l}|a_k-a_l|^{-2\gamma_k\gamma_l} \bigl(1+\vartheta_N(c)\bigr).
    \end{aligned}
\end{equation}

For macroscopic insertions, we can expand all the Barnes $G$-functions in \eqref{eq:gue-ins-part-fun} and obtain the following result. Following Remark~\ref{rem:gue-free-energy}, this confirms the Wiegmann--Zabrodin prediction for a family of potentials with a $(m+1)$-connected droplet.

\begin{thm}\label{thm:ginue-free-energy}
Let $a_1,\dots,a_m$ and $K\subset (0,\infty)^m$ be as in Assumption~\ref{ass:charge-growth}. Suppose that, for every $c\in K$,
\begin{equation}\label{eq:gue-disc-conditions-2}
    \bar D(a_k,\sqrt{c_k}) \cap\bar D(a_l,\sqrt{c_l})=\varnothing, \qquad k\neq l, \qquad \bigcup_{k=1}^m\bar D(a_k,\sqrt{c_k}) \subset D(0,\sqrt{1+|c|}).
\end{equation}
Then, as $N\to\infty$, uniformly for $\gamma\in\N^m$ with $c=\gamma/N\in K$,
\begin{equation}\label{eq:gue-free-energy}
    \log Z_{N}^{\rm{Gin},\gamma} =-I_Q N^2-\frac12 N\log N+ \frac N2\log(2\pi) + \frac{m-1}{12}\log N +\mathcal C_Q+O_K(N^{-2}),
\end{equation}
where
\[
    \begin{aligned}
        I_Q ={}&-\frac{(1+|c|)^2}{2}\Bigl(\log(1+|c|)-\frac32\Bigr) +\frac12\sum_{k=1}^m c_k^2\Bigl(\log c_k-\frac32\Bigr)\\
        &-\sum_{k=1}^m c_k|a_k|^2 +\sum_{k<l}c_kc_l\log|a_k-a_l|^2,\\
        \mathcal C_Q ={}&(1-m)\zeta'(-1) +\frac1{12}\log\frac{\prod_{k=1}^m c_k}{1+|c|}.
    \end{aligned}
\]
\end{thm}
\begin{proof}
See Section~\ref{sec:ginue}.
\end{proof}

Proposition~\ref{prop:hele-shaw-mass-condition} also applies to the elliptic Ginibre potential
\[
    V_\lambda(z)=\frac{|z|^2-\lambda\Re z^2}{1-\lambda^2}, \qquad 0\leq\lambda<1,
\]
for which $\Delta V_\lambda=(1-\lambda^2)^{-1}$. Together with the explicit unperturbed partition function, this allows us to recover and extend the free energy expansion in \cite[Thm.~2.2, Regime~I]{Byun-Yang-Yoo26} for a single macroscopic insertion on the real axis with $\gamma=Nc\in\N$.

\subsection{SrUE}

To obtain SrUE, we take $V(z)=\log(1+|z|^2)$ and $M=N+1$ in \eqref{eq:general-partition} and consider the normal random matrix $\mathsf S$ with law corresponding to $\E_{M,N}^V$ in \eqref{eq:normal-matrix-moment}. We write
\[
Z_N^{\mathrm{Sr},\gamma}=Z_{N+|\gamma|+1,N}^{V,\gamma},\qquad Z_N^{\mathrm{Sr}}=Z_{N++1,N}^{V}.
\]
The unperturbed partition function is given by
\begin{equation}\label{eq:srue-unperturbed-partition}
    Z_N^{\mathrm{Sr}}=\frac{G(N+1)^2}{(N!)^N},
\end{equation}
which follows from angular orthogonality and the beta integral \cite[Eq.~(5.12.3)]{DLMF}. Let $z_1,\dots,z_N$ be the eigenvalues of $\mathsf S$. Since $\mathsf S$ is normal, $\det(I_N+\mathsf S^*\mathsf S)=\prod_{j=1}^N(1+|z_j|^2)$, and hence by \eqref{eq:general-partition},
\[
    \E\Bigl[\frac{\prod_{k=1}^m|\det(a_k I_N-\mathsf{S})|^{2\gamma_k}}{\det(I_N+\mathsf S^*\mathsf S)^{|\gamma|}}\Bigr] = \E_{M,N}^V\Biggl[\prod_{j=1}^N\prod_{k=1}^m \biggl(\frac{|z_j-a_k|^2}{1+|z_j|^2}\biggr)^{\gamma_k}\Biggr] = \frac{Z_N^{\mathrm{Sr},\gamma}}{Z_N^{\mathrm{Sr}}}.
\]
The analogues of the discs in \eqref{eq:gue-disc-conditions} are spherical caps. For $a\in\C$ and $0\leq\mathfrak m<1+|c|$, the closed cap of mass $\mathfrak m$ centered at $a$ is given by
\begin{equation}\label{eq:srue-cap-map}
    \bar{D}_{\mathfrak{m}}^{\rm{Sr}}(a) =\psi_{\mathbb S,a}\left(\bar{D}\left(0,\sqrt{\frac{\mathfrak{m}}{1+|c|-\mathfrak{m}}}\right)\right), \qquad \psi_{\mathbb S,a}(z)=\frac{a+z}{1-\overline a z},
\end{equation}
see also \cite[Appendix~A]{Byun-Forrester-Lahiry25}. The rotation $\psi_{\mathbb S,a}$ of the Riemann sphere takes $0$ to $a$ and preserves the measure
\[
    d\nu^{\mathrm{Sr}}(z)=\frac{1+|c|}{(1+|z|^2)^2}dA(z),
\]
of total mass $1+|c|$. Since $\nu^{\mathrm{Sr}}(\bar D(0,r))=(1+|c|)r^2/(1+r^2)$, we have $\nu^{\mathrm{Sr}}(\bar D_{\mathfrak m}^{\mathrm{Sr}}(a))=\mathfrak m$. In the following theorem, we assume that the closed caps of masses $c_k$ centered at the $a_k$ are pairwise disjoint and that none contains $\infty$.

\begin{thm}\label{thm:srue-free-energy}
Let $a_1,\dots,a_m$ and $K$ be as in Assumption~\ref{ass:charge-growth}. Suppose that, for every $c\in K$,
\begin{equation}\label{eq:srue-cap-conditions}
    \bar{D}_{c_k}^{\rm{Sr}}(a_k) \cap\bar{D}_{c_l}^{\rm{Sr}}(a_l) =\varnothing,\qquad k\neq l,\qquad \bigcup_{k=1}^m\bar D_{c_k}^{\rm{Sr}}(a_k)\subset\C.
\end{equation}
There exist $C_K,\kappa_K>0$ and $N_K\in\N_0$ such that, for every $N\geq N_K$ and every $\gamma\in\N^m$ with $c=\gamma/N\in K$,
\begin{equation}\label{eq:srue-microscopic-free-energy}
    \begin{aligned}
        \E\Bigl[\frac{\prod_{k=1}^m|\det(a_k I_N-\mathsf{S})|^{2\gamma_k}}{\det(I_N+\mathsf S^*\mathsf S)^{|\gamma|}}\Bigr] ={}&\frac{\Gamma(N+1)^N G(N+|\gamma|+1)^{2-m}}{\Gamma(N+|\gamma|+1)^N G(N+1)^2} \prod_{k=1}^m\frac{G(N+|\gamma|-\gamma_k+1)}{G(\gamma_k+1)}\\
        &\times\frac{\prod_{k=1}^m (1+|a_k|^2)^{\gamma_k(N+|\gamma|-\gamma_k)}}{\prod_{k<l}|a_k-a_l|^{2\gamma_k\gamma_l}} \bigl(1+\vartheta_N(c)\bigr),
    \end{aligned}
\end{equation}
where $|\vartheta_N(c)|\leq C_K e^{-\kappa_K N}$.
\end{thm}
\begin{proof}
See Section~\ref{sec:srue}.
\end{proof}

\begin{rem}
    For fixed pairwise distinct points $a_1,\dots,a_m\in\C$, \eqref{eq:srue-cap-conditions} holds for every $c\in[0,\delta]^m$ if $\delta>0$ is sufficiently small. Thus Theorem~\ref{thm:srue-free-energy} applies if all $\gamma_k=o(N)$ as $N\to\infty$. If all $c_k>0$ and \eqref{eq:srue-cap-conditions} holds, the droplet for $Q(z)=(1+|c|)\log(1+|z|^2)-2\sum_{k=1}^m c_k\log|z-a_k|$ is the complement on the Riemann sphere of the open caps $D_{c_k}^{\mathrm{Sr}}(a_k)$ and its boundary has $m$ components, see \cite[Thm.~1]{Brauchart-Dragnev-Saff-Womersley18}.
\end{rem}

By \eqref{eq:srue-unperturbed-partition} and Theorem~\ref{thm:srue-free-energy}, we obtain
\begin{equation}\label{eq:srue-ins-part-fun}
    \begin{aligned}
        Z_N^{\mathrm{Sr},\gamma} ={}&\frac{G(N+|\gamma|+1)^{2-m}}{\Gamma(N+|\gamma|+1)^N} \prod_{k=1}^m \frac{G(N+|\gamma|-\gamma_k+1)}{G(\gamma_k+1)}\frac{\prod_{k=1}^m(1+|a_k|^2)^{\gamma_k(N+|\gamma|-\gamma_k)}}{\prod_{k<l}|a_k-a_l|^{2\gamma_k\gamma_l}}\\
        &\times \bigl(1+\vartheta_N(c)\bigr).
    \end{aligned}
\end{equation}

For microscopic insertions at the poles, see \cite{Byun-Kang-Seo-Yang25}. For two macroscopic insertions, the disjointness of the caps in \eqref{eq:srue-cap-conditions} corresponds to the post-critical phase of \cite{Byun-Forrester-Lahiry25}. The associated planar orthogonal polynomials in the pre-critical phase were studied in \cite{Byun-Forrester-Kuijlaars-Lahiry26}.

\subsection{TrUE}

To obtain TrUE, we take $V(z)=-\log(1-|z|^2)$ on $D(0,1)$ and $V=\infty$ elsewhere, $M=tN-1$ and consider the normal random matrix $\mathsf T$ with law corresponding to $\E_{M,N}^V$ in \eqref{eq:normal-matrix-moment}. We write
\[
Z_{tN,N}^{\mathrm{Tr},\gamma}=Z_{M,N}^{V,\gamma},\qquad Z_{tN,N}^{\mathrm{Tr}}=Z_{M,N}^{V}.
\]
The unperturbed partition function is given by
\begin{equation}\label{eq:true-unperturbed-partition}
Z_{tN,N}^{\mathrm{Tr}} =\frac{\Gamma(tN)^N G(N+1)G(tN+1)}{G((t+1)N+1)},
\end{equation}
which follows from angular orthogonality and the beta integral \cite[Eq.~(5.12.1)]{DLMF}. 

The analogues of the spherical caps in \eqref{eq:srue-cap-map} are hyperbolic discs. For $a\in\mathbb D$ and $\mathfrak m\geq0$, the closed hyperbolic disc of mass $\mathfrak m$ centered at $a$ is given by
\begin{equation}\label{eq:true-cap-map}
    \bar{D}_{\mathfrak{m}}^{\mathrm{Tr}}(a) =\psi_{\mathbb H,a}\left(\bar{D}\left(0,\sqrt{\frac{\mathfrak{m}}{t+\mathfrak{m}}}\right)\right), \qquad \psi_{\mathbb H,a}(z)=\frac{a+z}{1+\overline a z}.
\end{equation}
The automorphism $\psi_{\mathbb H,a}$ of $\mathbb D$ takes $0$ to $a$ and preserves the measure
\[
    d\nu^{\mathrm{Tr}}(z)=\frac{t}{(1-|z|^2)^2}dA(z).
\]
Since $\nu^{\mathrm{Tr}}(\bar D(0,r))=tr^2/(1-r^2)$ for $0\leq r<1$, we have $\nu^{\mathrm{Tr}}(\bar D_{\mathfrak m}^{\mathrm{Tr}}(a)) =\mathfrak m$. For $\tau>0$, the equilibrium probability measure for $tV/\tau$ is the restriction of $\tau^{-1}\nu^{\mathrm{Tr}}$ to the disc $\bar D_\tau^{\mathrm{Tr}}(0)=\bar D(0,\sqrt{\tau/(t+\tau)})$, see \cite[Thm.~3.1]{Petz-Reffy05}. In the following theorem, we assume that the closed hyperbolic discs of masses $c_k$ centered at the $a_k$ are pairwise disjoint and contained in the interior of $D_{1+|c|}^{\mathrm{Tr}}(0)$.

\begin{thm}\label{thm:tue-free-energy}
Fix $t>0$. Let $a_1,\dots,a_m\in\mathbb D$ and $K$ be as in Assumption~\ref{ass:charge-growth}. Suppose that, for every $c\in K$,
\begin{equation}\label{eq:tue-disc-conditions}
    \begin{aligned}
        \bar{D}_{c_k}^{\mathrm{Tr}}(a_k) \cap\bar{D}_{c_l}^{\mathrm{Tr}}(a_l) =\varnothing,\qquad k\neq l,\qquad \bigcup_{k=1}^m \bar{D}_{c_k}^{\mathrm{Tr}}(a_k) \subset D_{1+|c|}^{\mathrm{Tr}}(0).
    \end{aligned}
\end{equation}
There exist $C_{t,K},\kappa_{t,K}>0$ and $N_{t,K}\in\N_0$ such that, for every $N\geq N_{t,K}$ with $tN\in\N$ and every $\gamma\in\N^m$ with $c=\gamma/N\in K$,
\begin{equation}\label{eq:tue-microscopic-free-energy}
    \begin{aligned}
        \E\Bigl[\prod_{k=1}^m|\det(a_k I_N-\mathsf{T})|^{2\gamma_k}\Bigr] ={}&\frac{G(N+|\gamma|+1)G((t+1)N+1)}{G(N+1)G(tN+N+|\gamma|+1)} \prod_{k=1}^m\frac{G(tN+\gamma_k+1)} {G(tN+1)G(\gamma_k+1)}\\
        &\times\frac{\prod_{k=1}^m(1-|a_k|^2)^{-\gamma_k(tN+\gamma_k)}}{\prod_{k<l}|a_k-a_l|^{2\gamma_k\gamma_l}} \bigl(1+\vartheta_N(c)\bigr),
    \end{aligned}
\end{equation}
where $|\vartheta_N(c)|\leq C_{t,K}e^{-\kappa_{t,K}N}$.
\end{thm}
\begin{proof}
See Section~\ref{sec:tue}.
\end{proof}

By \eqref{eq:true-unperturbed-partition} and Theorem~\ref{thm:tue-free-energy}, we obtain
\begin{equation}\label{eq:tue-ins-part-fun}
    \begin{aligned}
        Z_{tN,N}^{\mathrm{Tr},\gamma} ={}&\frac{\Gamma(tN)^N G(N+|\gamma|+1)G(tN+1)^{1-m}} {G(tN+N+|\gamma|+1)} \prod_{k=1}^m \frac{G(tN+\gamma_k+1)}{G(\gamma_k+1)}\\
        &\times \frac{\prod_{k=1}^m (1-|a_k|^2)^{-\gamma_k(tN+\gamma_k)}}{\prod_{k<l}|a_k-a_l|^{2\gamma_k\gamma_l}} \bigl(1+\vartheta_N(c)\bigr).
    \end{aligned}
\end{equation}

\begin{rem}
    For fixed pairwise distinct points $a_1,\dots,a_m$ in $D_1^{\mathrm{Tr}}(0)=D(0,1/\sqrt{t+1})$, condition~\eqref{eq:tue-disc-conditions} holds for every $c\in[0,\delta]^m$ if $\delta>0$ is sufficiently small. Thus Theorem~\ref{thm:tue-free-energy} applies if all $\gamma_k=o(N)$ as $N\to\infty$.
\end{rem}

For a single microscopic insertion at $a$ with fixed $\gamma\in\N$, asymptotics for the moment in \eqref{eq:tue-microscopic-free-energy} in the regime of strong non-unitarity were obtained in \cite[Thm.~1.3]{Serebryakov-Simm-Dubach23}, uniformly in $a$ up to the boundary of $D_1^{\mathrm{Tr}}(0)$. Dea\~no, McLaughlin, Molag and Simm \cite[Thm.~1.4]{Deano-McLaughlin-Molag-Simm25} allow $a$ and $\gamma$ to vary over compact subsets of $D_1^{\mathrm{Tr}}(0)$ and $\{\gamma\in\C:\Re\gamma>-1\}$, respectively. For $a\neq0$, they also obtain asymptotics for the corresponding planar orthogonal polynomials, see \cite[Thm.~1.1]{Deano-McLaughlin-Molag-Simm25}.

\section{Joint moments and root functions}\label{sec:exact}

\subsection{Exact identity and proof of Theorem \ref{thm:exact-identity}} \label{sec:exact-identity}

The goal of this subsection is to prove Theorem~\ref{thm:exact-identity}. The starting point is the characteristic polynomial identity of Akemann and Vernizzi \cite[Eq.~(2.11)]{Akemann-Vernizzi03} in which we will take a confluent limit. Doing so will provide a natural connection to the root functions of Hedenmalm and Wennman \cite{Hedenmalm-Wennman20}. Throughout this subsection, $M>0$, $N\in\N_0$ and $\gamma_1,\dots,\gamma_m\in\N$.
\medbreak

Whenever $\mathcal P_{N+|\gamma|-1}\subset\mathcal A_{M,V}^2$, let $p_{M,k}^V$ be the monic orthogonal polynomial of degree $k$ for the weight $e^{-MV}dA$, with squared norm $h_{M,k}^V$. Thus
\begin{equation}\label{eq:general-orthogonality}
    \int_{\C}p_{M,k}^V(z)\overline{p_{M,l}^V(z)}e^{-MV(z)}\,dA(z) =h_{M,k}^V\delta_{kl},\qquad 0\leq k,l<N+|\gamma|.
\end{equation}
Andr\'eief's identity gives
\begin{equation}\label{eq:general-unperturbed-partition}
    Z_{M,n}^V=\prod_{k=0}^{n-1}h_{M,k}^V, \qquad 1\leq n\leq N+|\gamma|.
\end{equation}
For each integer $1\leq n\leq N+|\gamma|$, define the polynomial kernel
\begin{equation}\label{eq:general-polynomial-kernel}
    K_{M,n}^V(z,w) =\sum_{k=0}^{n-1}\frac{p_{M,k}^V(z)\overline{p_{M,k}^V(w)}}{h_{M,k}^V}.
\end{equation}

For positive integer multiplicities $\gamma_1,\dots,\gamma_m$, coalescing $\gamma_k$ insertion points at $a_k$ replaces kernel evaluations by Taylor coefficients of orders $0,\dots,\gamma_k-1$. We therefore introduce the $|\gamma|\times|\gamma|$ block matrix
\[
    \mathcal J_{M,N}^{V,\gamma} =\bigl[\mathcal J_{M,N}^{V,\gamma}[k,l]\bigr]_{k,l=1}^m, \qquad \mathcal J_{M,N}^{V,\gamma}[k,l]\in\C^{\gamma_k\times\gamma_l},
\]
with entries
\begin{equation}\label{eq:general-jet-matrix}
    (\mathcal J_{M,N}^{V,\gamma}[k,l])_{s,t} =\frac{1}{s!t!}\left.\partial_z^s\partial_{\overline w}^{t} K_{M,N+|\gamma|}^V(z,w)\right|_{z=a_k,w=a_l}, \qquad 0\leq s<\gamma_k,\quad 0\leq t<\gamma_l.
\end{equation}
The indices within each block are ordered increasingly.

\begin{prop}\label{prop:christoffel-general}
Let $a_1,\dots,a_m\in\C$ be pairwise distinct and let $\gamma_1,\dots,\gamma_m$ be positive integers. Assume $\mathcal P_{N+|\gamma|-1}\subset\mathcal A_{M,V}^2$. Then,
\begin{equation}\label{eq:christoffel-general}
    Z_{M,N}^{V,\gamma} =Z_{M,N+|\gamma|}^V \frac{\det\mathcal J_{M,N}^{V,\gamma}} {\prod_{k<l}|a_k-a_l|^{2\gamma_k\gamma_l}}.
\end{equation}
\end{prop}
\begin{proof}
For pairwise distinct $b_1,\dots,b_{|\gamma|}$, the identity in \cite[Eq.~(2.11)]{Akemann-Vernizzi03} and \eqref{eq:general-unperturbed-partition} give
\begin{equation}\label{eq:general-distinct-insertions}
    \begin{aligned}
        &\frac{1}{N!}\int_{\C^N}|\Delta_N(z)|^2 \prod_{i=1}^N\left(e^{-MV(z_i)} \prod_{\alpha=1}^{|\gamma|}|z_i-b_\alpha|^2\right) \prod_{i=1}^N dA(z_i) \\
        &\qquad =Z_{M,N+|\gamma|}^V \frac{\det[K_{M,N+|\gamma|}^V(b_\alpha,b_\beta)]_{\alpha,\beta=1}^{|\gamma|}} {|\Delta_{|\gamma|}(b)|^2}.
    \end{aligned}
\end{equation}
Although stated for $M=N$, its proof applies for every $M>0$. Group the points into tuples $\vec{b}_k$ of lengths $\gamma_k$ and let $\vec{b}_k\to(a_k,\dots,a_k)$ for $k=1,\dots,m$. Dominated convergence applies because $1,z^{N+|\gamma|-1}\in\mathcal A_{M,V}^2$ and the integrand is bounded by a constant times $\prod_{i=1}^N\bigl(1+|z_i|^{2(N+|\gamma|-1)}\bigr)e^{-MV(z_i)}$. The left hand side of \eqref{eq:general-distinct-insertions} therefore tends to $Z_{M,N}^{V,\gamma}$. For each $k$ and $1\leq j\leq\gamma_k$, we replace row $j$ in the group $\vec{b}_k$ by the divided difference at the first $j$ entries of that group. We do the same for the columns at the conjugate entries. These triangular transformations divide the determinant by $\prod_{k=1}^m|\Delta_{\gamma_k}(\vec{b}_k)|^2$. Thus
\[
    \lim_{\vec{b}_k\to(a_k,\dots,a_k)} \frac{\det[K_{M,N+|\gamma|}^V(b_\alpha,b_\beta)]} {\prod_{k=1}^m|\Delta_{\gamma_k}(\vec{b}_k)|^2} =\det\mathcal J_{M,N}^{V,\gamma}.
\]
Indeed, the kernel \eqref{eq:general-polynomial-kernel} is a polynomial in $z$ and $\overline w$, so the divided differences of orders $s$ and $t$ converge to $\partial_z^s/s!$ and $\partial_{\overline w}^t/t!$ applied to the kernel, see also \cite[Sect. 3.4]{ClaeysZhang26}. The remaining Vandermonde factors tend to $\prod_{k<l}|a_k-a_l|^{2\gamma_k\gamma_l}$, proving \eqref{eq:christoffel-general}.
\end{proof}

We now write the matrix $\mathcal J_{M,N}^{V,\gamma}$ as a Gram matrix for the inner product \eqref{eq:general-inner-product}. For $a\in\C$ and $s\in\N$, define
\begin{equation}\label{eq:general-jet-representers}
    \mathfrak{j}_{M,N,a,s}^{V,\gamma}(z) =\frac{1}{s!}\left.\partial_{\overline w}^{s}K_{M,N+|\gamma|}^V(z,w)\right|_{w=a} =\sum_{j=0}^{N+|\gamma|-1} \frac{p_{M,j}^V(z)\overline{(p_{M,j}^V)^{(s)}(a)}}{h_{M,j}^V s!}.
\end{equation}
For $p\in\mathcal P_{N+|\gamma|-1}$, orthogonality gives
\begin{equation}\label{eq:general-jet-reproducing}
    \langle\mathfrak{j}_{M,N,a,s}^{V,\gamma},p\rangle_{M,V} =\frac{1}{s!}p^{(s)}(a).
\end{equation}
It then follows from from \eqref{eq:general-jet-matrix} and \eqref{eq:general-jet-representers} that
\begin{equation}\label{eq:general-jet-gram}
    (\mathcal J_{M,N}^{V,\gamma}[k,l])_{s,t} =\frac{1}{s!}\bigl(\mathfrak{j}_{M,N,a_l,t}^{V,\gamma}\bigr)^{(s)}(a_k) =\langle\mathfrak{j}_{M,N,a_k,s}^{V,\gamma},\mathfrak{j}_{M,N,a_l,t}^{V,\gamma}\rangle_{M,V},
\end{equation}
for $1\leq k,l\leq m$, $0\leq s<\gamma_k$ and $0\leq t<\gamma_l$. The functions in the inner product span the orthogonal complements of polynomial vanishing spaces. For $d\in\N$, $a\in\C$ and $s\in\N$, define
\begin{equation}\label{eq:general-vanishing-space}
    \mathcal{V}_{d,a,s} =\bigl\{p\in\mathcal P_d:p(z)=O((z-a)^{s+1}),\ z\to a\bigr\}.
\end{equation}
In the next proposition, the orthogonal complement is taken in $\mathcal P_{N+|\gamma|-1}$ with respect to $\langle\cdot,\cdot\rangle_{M,V}$.

\begin{prop}\label{prop:general-jet-complement}
Assume $\mathcal P_{N+|\gamma|-1}\subset\mathcal A_{M,V}^2$. Let $a\in\C$ and $s\in\N$ with $s<N+|\gamma|$. Then the polynomials $\mathfrak{j}_{M,N,a,t}^{V,\gamma}$, $0\leq t\leq s$, form a basis of $\bigl(\mathcal{V}_{N+|\gamma|-1,a,s}\bigr)^\perp$.
\end{prop}
\begin{proof}
By \eqref{eq:general-jet-reproducing}, a polynomial $p\in\mathcal P_{N+|\gamma|-1}$ belongs to $\mathcal{V}_{N+|\gamma|-1,a,s}$ if and only if it is orthogonal to $\mathfrak{j}_{M,N,a,t}^{V,\gamma}$ for $0\leq t\leq s$. Taking orthogonal complements gives
\begin{equation}\label{eq:general-jet-complement}
    \bigl(\mathcal{V}_{N+|\gamma|-1,a,s}\bigr)^\perp =\spanop\bigl\{\mathfrak{j}_{M,N,a,0}^{V,\gamma},\dots, \mathfrak{j}_{M,N,a,s}^{V,\gamma}\bigr\}.
\end{equation}
Since $s<N+|\gamma|$, the first $s+1$ Taylor coefficients can be prescribed independently in $\mathcal P_{N+|\gamma|-1}$. The complement therefore has dimension $s+1$, so the spanning family is a basis.
\end{proof}

We next relate the normalization $h_{M,a,s}$ from Section~\ref{sec:main} to norm minimization. This also proves existence and uniqueness in Definition~\ref{def:general-root-function}.

\begin{prop}\label{prop:general-root-minimization}
Let $a\in\C$ and $s\in\N$ satisfy $\mathcal A_{M,V,a,s-1}^2\neq\{0\}$. The minimum in \eqref{eq:entire-root-minimization} is attained by a unique function $q$. The unique maximizer in \eqref{eq:general-root-maximization} is
\begin{equation}\label{eq:general-root-normalization}
    \mathrm{k}_{M,a,s}^V=\frac{q}{\|q\|_{M,V}}.
\end{equation}
\end{prop}
\begin{proof}
Let $v\in\mathcal{A}_{M,V,a,s-1}^2$ be the Riesz representer of the $s$-th Taylor coefficient, so that
\[
    \langle v,f\rangle_{M,V}=\frac{1}{s!}f^{(s)}(a), \qquad f\in\mathcal{A}_{M,V,a,s-1}^2.
\]
Choose a nonzero $h\in\mathcal A_{M,V,a,s-1}^2$ and let $r\geq s$ be its vanishing order at $a$. The entire function $H(z)=h(z)/(z-a)^{r-s}$ belongs to $\mathcal A_{M,V,a,s-1}^2$: on $D(a,1)$, both $H$ and $e^{-MV}$ are bounded, while $|H|\leq|h|$ on its complement. Since $H$ has vanishing order exactly $s$, the functional is nonzero and $v\neq0$. Cauchy--Schwarz gives
\[
    \Re f^{(s)}(a) \leq s!\,\|v\|_{M,V}\|f\|_{M,V},
\]
so the maximum on the unit ball is $s!\,\|v\|_{M,V}$, attained only at $f=v/\|v\|_{M,V}$. By the definition in Section~\ref{sec:main}, $h_{M,a,s}=\|v\|_{M,V}^{-2}$. Every admissible $f$ in \eqref{eq:entire-root-minimization} satisfies $\langle v,f\rangle_{M,V}=1$, hence $\|f\|_{M,V}^2\geq h_{M,a,s}$, with equality precisely at $q=v/\|v\|_{M,V}^2$. This proves the minimum formula and \eqref{eq:general-root-normalization}.
\end{proof}

The nested vanishing conditions give an orthogonal decomposition in terms of the root functions. Orthogonal complements are taken in $\mathcal{A}_{M,V}^2$ with respect to $\langle\cdot,\cdot\rangle_{M,V}$.

\begin{prop}\label{prop:entire-root-complement}
Let $a\in\C$ and $s\in\N$. Assume $\mathcal P_s\subset\mathcal A_{M,V}^2$. Then $(\mathrm{k}_{M,a,t}^V)_{t=0}^s$ is an orthonormal basis of $(\mathcal A_{M,V,a,s}^2)^\perp$. In particular,
\begin{equation}\label{eq:entire-root-complement}
    \mathcal{A}_{M,V}^2 =\spanop\{\mathrm{k}_{M,a,0}^V,\dots,\mathrm{k}_{M,a,s}^V\} \oplus\mathcal{A}_{M,V,a,s}^2.
\end{equation}
If $\cup_{s\geq 0} \mathcal P_s \subset \mathcal A_{M,V}^2$, the full sequence $(\mathrm{k}_{M,a,s}^V)_{s\in\N}$ is an orthonormal basis of $\mathcal A_{M,V}^2$.
\end{prop}
\begin{proof}
The proof of Proposition~\ref{prop:general-root-minimization} gives
\begin{equation}\label{eq:entire-root-reproducing}
    \langle\mathrm{k}_{M,a,s}^V,f\rangle_{M,V} = \frac{\sqrt{h_{M,a,s}}}{s!}f^{(s)}(a), \qquad f\in\mathcal{A}_{M,V,a,s-1}^2.
\end{equation}
The kernel of this nonzero functional is $\mathcal{A}_{M,V,a,s}^2$, so $\mathrm{k}_{M,a,s}^V$ spans its orthogonal complement in $\mathcal{A}_{M,V,a,s-1}^2$. Therefore,
\[
    \mathcal{A}_{M,V,a,s-1}^2 =\spanop\{\mathrm{k}_{M,a,s}^V\}\oplus\mathcal{A}_{M,V,a,s}^2.
\]
Iterating from $0$ to $s$ proves \eqref{eq:entire-root-complement} and orthonormality. If all polynomials belong to $\mathcal A_{M,V}^2$ and $f$ is orthogonal to every root function, then $f\in\mathcal A_{M,V,a,s}^2$ for every $s$. All its Taylor coefficients at $a$ vanish, hence $f=0$. This proves completeness.
\end{proof}

Projecting the root functions gives bases for the corresponding polynomial complements. In the next proposition, orthogonal complements are taken in $\mathcal P_d$.

\begin{prop}\label{prop:projected-root-complement}
Let $a\in\C$ and $d\in\N$. Assume $\mathcal P_d\subset\mathcal A_{M,V}^2$. For $s\in\{0,\dots,d\}$, the sequence $(\pi_{d+1}\mathrm{k}_{M,a,t}^V)_{t=0}^s$ is a basis of $(\mathcal{V}_{d,a,s})^\perp$. In particular,
\begin{equation}\label{eq:projected-root-complement}
    \mathcal P_d =\spanop\{\pi_{d+1}\mathrm{k}_{M,a,0}^V,\dots, \pi_{d+1}\mathrm{k}_{M,a,s}^V\}\oplus\mathcal{V}_{d,a,s}.
\end{equation}
The full sequence $(\pi_{d+1}\mathrm{k}_{M,a,s}^V)_{s=0}^d$ is a basis of $\mathcal P_d$.
\end{prop}
\begin{proof}
For $p\in\mathcal P_d$ and $0\leq t\leq s$, orthogonal projection gives
\[
    \langle\pi_{d+1}\mathrm{k}_{M,a,t}^V,p\rangle_{M,V} =\langle\mathrm{k}_{M,a,t}^V,p\rangle_{M,V}.
\]
By Proposition~\ref{prop:entire-root-complement}, these inner products all vanish exactly when $p\in\mathcal P_d\cap\mathcal{A}_{M,V,a,s}^2=\mathcal{V}_{d,a,s}$. Taking orthogonal complements proves \eqref{eq:projected-root-complement}. The $s+1$ Taylor conditions are independent on $\mathcal P_d$, so the complement has dimension $s+1$ and the spanning family is a basis. The last assertion holds because $\mathcal{V}_{d,a,d}=\{0\}$.
\end{proof}

An alternative basis is obtained by restricting the minimum problem \eqref{eq:entire-root-minimization} to $\mathcal P_d$.

\begin{rem}\label{rem:projected-root-orthonormal-basis}
Let $a\in\C$, $d\in\N$ and $s\in\{0,\dots,d\}$. Assume $\mathcal P_d\subset\mathcal A_{M,V}^2$. For each $t\in\{0,\dots,s\}$, let $q_t$ be the unique minimizer of
\[
    \min\bigl\{\|p\|_{M,V}^2:p\in\mathcal P_d, \quad p(z)=(z-a)^t+O((z-a)^{t+1}),\ z\to a\bigr\}.
\]
Then $(q_t/\|q_t\|_{M,V})_{t=0}^s$ is an orthonormal basis of $(\mathcal{V}_{d,a,s})^\perp$.
\end{rem}

We now express matrix $\mathcal J_{M,N}^{V,\gamma}$ through the Gram matrix of the projected root functions and the minima $h_{M,a,s}$.

\begin{prop}\label{prop:projected-root-gram}
Assume $\mathcal P_{N+|\gamma|-1}\subset\mathcal A_{M,V}^2$. Then the Gram matrix \eqref{eq:projected-root-gram-matrix} satisfies
\begin{equation}\label{eq:projected-root-determinant}
    \det\mathcal J_{M,N}^{V,\gamma} =\frac{\det\mathcal G_{M,N}^{V,\gamma}} {\prod_{k=1}^m\prod_{s=0}^{\gamma_k-1} h_{M,a_k,s}}.
\end{equation}
\end{prop}
\begin{proof}
Set $d=N+|\gamma|-1$. For $0\leq s<\gamma_k$, decompose $p\in\mathcal P_d$ as in \eqref{eq:entire-root-complement} with $a=a_k$. The term in $\mathcal A_{M,V,a_k,s}^2$ vanishes to order at least $s+1$ at $a_k$. Taking the $s$-th Taylor coefficient, we obtain
\[
    \frac{1}{s!}p^{(s)}(a_k) =\frac{1}{s!}\sum_{r=0}^s(\mathrm{k}_{M,a_k,r}^V)^{(s)}(a_k) \langle\mathrm{k}_{M,a_k,r}^V,p\rangle_{M,V}.
\]
Since $\langle\mathrm{k}_{M,a_k,r}^V,p\rangle_{M,V}=\langle\pi_{d+1}\mathrm{k}_{M,a_k,r}^V,p\rangle_{M,V}$, \eqref{eq:general-jet-reproducing} then implies that
\[
    \mathfrak{j}_{M,N,a_k,s}^{V,\gamma} =\frac{1}{s!}\sum_{r=0}^s\overline{(\mathrm{k}_{M,a_k,r}^V)^{(s)}(a_k)} \,\pi_{d+1}\mathrm{k}_{M,a_k,r}^V.
\]
Define $\Lambda=\diag(\Lambda^{[1]},\dots,\Lambda^{[m]})$ by
\[
   \Lambda^{[k]}_{s,t}=\frac{1}{s!}(\mathrm{k}_{M,a_k,t}^V)^{(s)}(a_k), \qquad 0\leq s,t<\gamma_k.
\]
Substitution into \eqref{eq:general-jet-gram} gives
\begin{equation}\label{eq:projected-root-congruence}
    \mathcal J_{M,N}^{V,\gamma} =\Lambda\mathcal G_{M,N}^{V,\gamma}\Lambda^*.
\end{equation}
Each $\Lambda^{[k]}$ is lower triangular because $\mathrm{k}_{M,a_k,t}^V$ vanishes to order $t$ at $a_k$. By \eqref{eq:general-root-normalization},
\[
    \Lambda^{[k]}_{s,s} =\frac{1}{s!}(\mathrm{k}_{M,a_k,s}^V)^{(s)}(a_k) =h_{M,a_k,s}^{-\frac{1}{2}}>0.
\]
Taking determinants finishes the proof.
\end{proof}

\begin{proof}[Proof of Theorem~\ref{thm:exact-identity}]
\phantomsection\label{proof:exact-identity}%
If $|\gamma|=0$, both sides of \eqref{eq:main-exact-identity} equal one. Otherwise we may omit the points $a_k$ with $\gamma_k=0$. Substituting \eqref{eq:projected-root-determinant} into \eqref{eq:christoffel-general} and dividing by $Z_{M,N}^V$ yields \eqref{eq:main-exact-identity} by \eqref{eq:normal-matrix-moment}.
\end{proof}

\subsection{A localization criterion}\label{sec:negligibility-criterion}

We now give sufficient conditions for the Gram determinant in \eqref{eq:main-exact-identity} to be close to one. We start with an elementary observation.

\begin{cor}\label{cor:projected-root-determinant-bound}
Assume that $a_1,\dots,a_m\in\C$ are pairwise distinct and that $\mathcal P_{N+|\gamma|-1}\subset\mathcal A_{M,V}^2$. Then,
\begin{equation}\label{eq:projected-root-determinant-bound}
    0<\det\mathcal G_{M,N}^{V,\gamma}\leq1.
\end{equation}
\end{cor}
\begin{proof}
\setlength{\emergencystretch}{1.5em} The partition functions and the minima $h_{M,a_k,s}$ are positive, so \eqref{eq:main-exact-identity} implies that $\det\mathcal G_{M,N}^{V,\gamma}>0$. Since the root functions have norm one and orthogonal projection does not increase the norm, Hadamard's inequality gives
\[
    \det\mathcal G_{M,N}^{V,\gamma} \leq\prod_{k=1}^m\prod_{s=0}^{\gamma_k-1} \|\pi_{N+|\gamma|}\mathrm{k}_{M,a_k,s}^V\|_{M,V}^2 \leq1.\qedhere
\]
\end{proof}

To give a more precise estimate of the determinant, we bound the trace norm of the difference between the Gram matrix and the identity in terms of the norms of the root functions restricted to the exterior of disjoint sets and the error of polynomial projection. We write $\|A\|_1$ and $\|A\|_{\mathrm{HS}}$ for the trace and Hilbert--Schmidt norms, and use $\|A\|_{\mathrm{op}}\leq\|A\|_1\leq n^{1/2}\|A\|_{\mathrm{HS}}$ for an $n\times n$ matrix $A$.

\begin{prop}\label{prop:projected-trace-norm}
Assume $\mathcal P_{N+|\gamma|-1}\subset\mathcal A_{M,V}^2$. Let $D_1,\dots,D_m\subset\mathbb C$ be pairwise disjoint Borel sets. Suppose that $\varepsilon,\rho\ge0$ satisfy
\begin{equation}\label{eq:root-leakage}
    \int_{\mathbb C\setminus D_k}|\mathrm k^V_{M,a_k,s}(z)|^2e^{-MV(z)}\,dA(z)\le\varepsilon, \qquad 1\le k\le m,\quad 0\le s<\gamma_k,
\end{equation}
and
\begin{equation}\label{eq:root-projection-error}
    \|(I-\pi_{N+|\gamma|})\mathrm k^V_{M,a_k,s}\|_{M,V}^2\le\rho, \qquad 1\le k\le m,\quad 0\le s<\gamma_k.
\end{equation}
Then
\[
    \|\mathcal G^{V,\gamma}_{M,N}-I_{|\gamma|}\|_1 \le2|\gamma|^{3/2}\sqrt\varepsilon+|\gamma|\rho.
\]
If $\|\mathcal G^{V,\gamma}_{M,N}-I_{|\gamma|}\|_1 \leq \frac{1}{2}$, then
\[
    |\log\det\mathcal G^{V,\gamma}_{M,N}| \le4|\gamma|^{3/2}\sqrt\varepsilon+2|\gamma|\rho.
\]
\end{prop}

\begin{proof}
Define the matrices $H^{V,\gamma}_{M,N}$ and $E^{V,\gamma}_{M,N}$ by replacing $\pi_{N+|\gamma|}$ in \eqref{eq:projected-root-gram-matrix} by $I$ and $I-\pi_{N+|\gamma|}$ respectively. Since $\pi_{N+|\gamma|}$ is an orthogonal projection,
\[
    \mathcal G^{V,\gamma}_{M,N}=H^{V,\gamma}_{M,N}-E^{V,\gamma}_{M,N}.
\]

Proposition~\ref{prop:entire-root-complement} gives $H^{V,\gamma}_{M,N}[k,k]=I_{\gamma_k}$. For $k\neq l$, split the inner product over $D_k$ and its complement. Since $D_k\cap D_l=\emptyset$, Cauchy--Schwarz, the unit norms and \eqref{eq:root-leakage} yield
\[
    |\langle\mathrm k^V_{M,a_k,s},\mathrm k^V_{M,a_l,t}\rangle_{M,V}| \le2\sqrt\varepsilon.
\]
There are $\sum_{k\ne l}\gamma_k\gamma_l\leq|\gamma|^2$ entries outside the diagonal blocks. Hence,
\[
    \|H^{V,\gamma}_{M,N}-I_{|\gamma|}\|_1 \le|\gamma|^{\frac{1}{2}}\|H^{V,\gamma}_{M,N}-I_{|\gamma|}\|_{\mathrm{HS}} \le2|\gamma|^{\frac{3}{2}}\sqrt\varepsilon.
\]
Moreover, $E^{V,\gamma}_{M,N}$ is positive semidefinite, so \eqref{eq:root-projection-error} gives
\[
    \|E^{V,\gamma}_{M,N}\|_1=\operatorname{Tr}E^{V,\gamma}_{M,N} \le|\gamma|\rho.
\]
For the logarithmic estimate, write the eigenvalues of $\mathcal G^{V,\gamma}_{M,N}$ as $1+\lambda_1,\dots,1+\lambda_{|\gamma|}$. Since $\sum_j|\lambda_j|=\|\mathcal G^{V,\gamma}_{M,N}-I_{|\gamma|}\|_1\le\frac{1}{2}$, the inequality $|\log(1+x)|\le2|x|$ for $|x|\le\frac{1}{2}$ gives
\[
    |\log\det\mathcal G^{V,\gamma}_{M,N}| \le2\sum_{j=1}^{|\gamma|}|\lambda_j| \le4|\gamma|^{\frac{3}{2}}\sqrt\varepsilon+2|\gamma|\rho.\qedhere
\]
\end{proof}

\begin{rem}
The estimate \eqref{eq:root-leakage} expresses the localization of $\mathrm k^V_{M,a_k,s}$ in $D_k$, while \eqref{eq:root-projection-error} estimates the error in approximating the root function by a polynomial of degree at most $N+|\gamma|-1$ in the norm $\|\cdot\|_{M,V}$. Heuristically, both estimates should hold with small errors for a broad class of potentials. Under Assumption~\ref{ass:mass-condition} we show that both errors are exponentially small. For SrUE the root functions are themselves polynomials of degree at most $N+|\gamma|-1$, so that \eqref{eq:root-projection-error} holds with $\rho=0$.
\end{rem}
\section{Root function estimates}\label{sec:root-asymptotics}

\subsection{Hörmander's estimate for subharmonic weights}

The following result will play a central role in our analysis. Throughout, $\bar\partial=\tfrac12(\partial_x+i\partial_y)$ and $\Delta=\partial\bar\partial=\tfrac14(\partial_x^2+\partial_y^2)$.

\begin{prop}\label{prop:hormander}
Let $\Phi$ be subharmonic on $\C$, and let $f\in L^2_{\mathrm{loc}}(\C)$. Suppose that a nonnegative, locally bounded Borel function $H$ satisfies
\begin{equation}\label{eq:horhy}
    \int_E |f|^2\,dA\leq\int_E H\,d(\Delta_{\rm distr}\Phi)
\end{equation}
for every Borel set $E\subset\C$, where $A$ denotes normalized area measure on $\C$ and $\Delta_{\rm distr}$ denotes the distributional Laplacian. Then there exists $u\in L^2_{\mathrm{loc}}(\C)$ such that
\begin{equation}\label{eq:hormander}
    \bar\partial u=f,\qquad \int_{\C}|u|^2e^{-\Phi}dA \leq\int_{\C}H e^{-\Phi}dA,
\end{equation}
where the equation holds in the distributional sense.
\end{prop}
\begin{proof}
Apply \cite[Thm.~2.1]{Blocki14} with $\Omega=\C$, $\varphi=\Phi$ and $\alpha=f\,d\overline z$. In one complex dimension $\Phi$ is plurisubharmonic and $\bar\partial\alpha=0$. With our normalization,
\[
    i\overline\alpha\wedge\alpha=2\pi|f|^2dA, \qquad i\partial\bar\partial\Phi=2\pi\Delta_{\rm distr}\Phi.
\]
Thus \eqref{eq:horhy} is equivalent to the inequality in \cite[Eq.~(2.2)]{Blocki14}, from which \eqref{eq:hormander} follows.
\end{proof}

For a subharmonic function $\Phi$, the distributional Laplacian $\Delta_{\rm distr}\Phi$ is a positive Radon measure, characterized by
\[
    \int_{\C}\chi\,d(\Delta_{\rm distr}\Phi) =\int_{\C}\Phi\,\Delta\chi\,dA, \qquad \chi\in C_c^\infty(\C).
\]
Equivalently, one may integrate against nonnegative test functions $\chi\in C_c^\infty(\C)$ instead of the indicators of Borel sets in \eqref{eq:horhy}.

If $\Phi\in C^2(\C)$, then $\Delta_{\rm distr}\Phi=(\Delta\Phi) A$, so the measure inequality reduces to $|f|^2\leq H\Delta\Phi$ almost everywhere. When $\Delta\Phi>0$ and $f$ is continuous and compactly supported, the choice $H=|f|^2/\Delta\Phi$ recovers the usual form of H\"ormander's estimate \cite{Hormander65}:
\[
    \int_{\C}|u|^2e^{-\Phi}dA \leq\int_{\C}\frac{|f|^2}{\Delta\Phi}e^{-\Phi}dA,
\]
which appears in, e.g., \cite[Eq.~(4.5)]{Ameur-Hedenmalm-Makarov10}.

We require the weaker form in Proposition~\ref{prop:hormander}, which also permits, e.g., $\Phi(z)=|z|^2+2\gamma\log|z-a|$, with $\gamma>0$. In that case,
\[
    \Delta_{\rm distr}\Phi=A+\gamma\delta_a, \qquad H\Delta_{\rm distr}\Phi=H\,A+\gamma H(a)\delta_a.
\]

\subsection{Potentials with locally radial Laplacian}\label{sec:mass-condition}

We start with the proof of Proposition~\ref{prop:hele-shaw-mass-condition}.

\begin{proof}[Proof of Proposition~\ref{prop:hele-shaw-mass-condition}]
\phantomsection\label{proof:hele-shaw-mass-condition}%
Take $\psi_k(w)=a_k+w$ and
\[
    R_k^2=\frac{\max_{c\in K}c_k+\eta}{\sigma},\qquad R_{k,c}^2=\frac{c_k+\eta/2}{\sigma}.
\]
Since the maximum is attained, $D(a_k,R_k)\subset U$, so that \eqref{eq:mass-radial} holds with $q_k=\sigma$. Moreover, $R_{k,c}<R_k$ and
\[
    \int_{D(a_k,R_{k,c})}\Delta V(z)\,dA(z) =\sigma R_{k,c}^2=c_k+\frac{\eta}{2}.
\]
Thus Assumption~\ref{ass:mass-condition} holds with $\eta$ replaced by $\eta/2$. Since $V(a_k+w)-\sigma|w|^2$ is harmonic on $D(0,R_k)$, we have $v_k(x)=\sigma x$.
\end{proof}

Throughout the remainder of this subsection, we will work under Assumption~\ref{ass:mass-condition}. We take $M=N$, $N\in\N_0$ and $\gamma\in\N^m$ with $c=\gamma/N\in K$. Define
\begin{equation}\label{eq:mass-scaling}
    \tau_c=1+|c|,\qquad \tau_K=\max_{c\in K}\tau_c.
\end{equation}
The constants $C,\kappa>0$ and $N_0$ depend only on $K$, $\eta$, the fixed potential $V$ and conformal maps $\psi_k$, independently of $N,\gamma,k,s$ in the stated ranges. Their values may change from line to line.
\medbreak

It will be convenient to write
\[
        \mathfrak M_k(x)=\int_0^xq_k(t)dt,\qquad 0\leq x\leq R_k^2,
    \]
and denote
\[
\sigma_k=\min_{0\leq x\leq R_k^2}q_k(x)>0, \qquad Q_k=\max_{0\leq x\leq R_k^2}q_k(x)<\infty.
\]
Changing variables $z\mapsto \psi_k(w)$ and using \eqref{eq:mass-radial}, we obtain
\[
 \int_{U_{k,c}}\Delta V(z)dA(z) =\mathfrak M_k(R_{k,c}^2).
\]

The potentials that satisfy Assumption~\ref{ass:mass-condition}(ii) admit the following decomposition.

\begin{prop}\label{prop:mass-decomposition}
For each $1\leq k\leq m$, there is a unique pair of functions $v_k$ and $g_k$ such that
\begin{equation}\label{eq:mass-decomposition}
    V(\psi_k(w))=V(a_k)+v_k(|w|^2)+2\Re g_k(w), \qquad |w|<R_k,
\end{equation}
where $v_k\in C^1([0,R_k^2])$, $g_k$ is holomorphic on $D(0,R_k)$, and $v_k(0)=g_k(0)=0$. Moreover,
\begin{equation}\label{eq:mass-decomposition2}
    xv_k'(x)=\mathfrak M_k(x),\qquad 0\leq x\leq R_k^2.
\end{equation}
\end{prop}
\begin{proof}
For $0\leq x\leq R_k^2$, define
\[
    v_k(x)=\int_0^x\frac{\mathfrak M_k(t)}t dt.
\]
The integrand extends continuously to zero with value $q_k(0)$, so $v_k\in C^1([0,R_k^2])$. For $x=|w|^2\in(0,R_k^2)$, we have $\Delta_w v_k(|w|^2)=(xv_k'(x))'=q_k(x)$. By \eqref{eq:mass-radial}, the function $V\circ\psi_k-V(a_k)-v_k(|w|^2)$ is harmonic on the punctured disc. It extends harmonically across zero by continuity and vanishes there. Hence it equals $2\Re g_k$ for a unique holomorphic function $g_k$ with $g_k(0)=0$. Uniqueness of $v_k$ follows because a radial harmonic function on the disc is constant.
\end{proof}

For $1\leq k\leq m$ and $s\in\N$, the quantity in \eqref{eq:conformal-B} satisfies
\begin{equation}\label{eq:mass-local-norm}
    \mathfrak h^{V,\psi}_{N,a_k,s} =\min_f\int_{U_k}|f|^2e^{-NV}\,dA,
\end{equation}
where the minimum is taken over all functions $f$ holomorphic on $U_k=\psi_k(D(0,R_k))$ with $f(z)=(z-a_k)^s+O((z-a_k)^{s+1})$ as $z\to a_k$. This is the case $r=R_k$ of the following proposition. The bound on smaller domains will be helpful in later estimates of the root functions.

\begin{prop}\label{prop:mass-lower-bound}
Let $1\leq k\leq m$, $s\in\N$ and $0<r\leq R_k$. Suppose that $f$ is holomorphic on $\psi_k(D(0,r))$ and satisfies
\[
    f(z)=(z-a_k)^s+O((z-a_k)^{s+1}),\qquad z\to a_k.
\]
Then
\begin{equation}\label{eq:mass-local-lower-bound}
    \int_{\psi_k(D(0,r))}|f(z)|^2e^{-NV(z)}dA(z) \geq|\psi_k'(0)|^{2(s+1)}e^{-NV(a_k)} \int_0^{r^2}x^se^{-Nv_k(x)}dx.
\end{equation}
Equality holds if and only if $f$ is the restriction of the function $F_{k,s}$ defined by
\begin{equation}\label{eq:mass-local-model}
    F_{k,s}(\psi_k(w))\psi_k'(w) =\psi_k'(0)^{s+1}w^se^{Ng_k(w)},\qquad |w|<R_k.
\end{equation}
\end{prop}
\begin{proof}
As $\psi_k(w)-a_k=\psi_k'(0)w+O(w^2)$ and $g_k(0)=0$, the Taylor normalization of $f$ gives
\[
    \frac{f(\psi_k(w))\psi_k'(w)e^{-Ng_k(w)}}{\psi_k'(0)^{s+1}} =\sum_{j=s}^\infty b_jw^j,\qquad b_s=1.
\]
We now use \eqref{eq:mass-decomposition} after applying the change variables $z\mapsto \psi_k(w)$. Angular orthogonality and Tonelli's theorem give
\[
    \int_{\psi_k(D(0,r))}|f|^2e^{-NV}dA =|\psi_k'(0)|^{2(s+1)}e^{-NV(a_k)} \sum_{j=s}^\infty|b_j|^2\int_0^{r^2}x^je^{-Nv_k(x)}dx.
\]
Retaining the term $j=s$ proves the bound. Equality holds precisely when $b_j=0$ for all $j>s$, leading to \eqref{eq:mass-local-model}.
\end{proof}

To pass from the local minimizer in \eqref{eq:mass-local-norm} to the polynomial competitor in Proposition~\ref{prop:mass-competitor}, we use \eqref{eq:mass-confinement} and \eqref{eq:mass-bulk} to construct a subharmonic minorant $P_c$ of $V/2$.

\begin{prop}\label{prop:mass-minorant}
For every $c\in K$, there is a subharmonic function $P_c$ on $\C$ satisfying
\begin{equation}\label{eq:mass-minorant}
    \begin{aligned}
        &P_c\leq\frac V2\quad\text{on }\C,\qquad P_c=\frac V2\quad\text{on }\bigcup_{k=1}^m U_{k,c},\\
        &P_c(z)=\tau_c\log|z|+O(1),\quad |z|\to\infty.
    \end{aligned}
\end{equation}
Moreover, for every $N\in\N_0$ and $\gamma\in\N^m$ with $c=\gamma/N\in K$, we have $\mathcal P_{N+|\gamma|-1}\subset\mathcal A_{N,V}^2$.
\end{prop}
\begin{proof}
By \eqref{eq:mass-confinement} we may choose $\varepsilon>0$ such that $\tau_K+\varepsilon<\tau_V$. For $|z|$ sufficiently large we then have
\[
    V(z)\geq(\tau_K+\varepsilon)\log|z|^2.
\]
In particular, $V(z)-2\tau_c\log|z|\to\infty$ as $|z|\to\infty$, uniformly for $c\in K$. Since $V$ is continuous, the obstacle envelope
\begin{equation}\label{eq:obstacle}
\widehat V_{\tau_c} =\left(\sup\{u\in\operatorname{SH}(\C):u\leq V,\
        u(z)\leq2\tau_c\log|z|+O(1),\ |z|\to\infty\}\right)^*,
\end{equation}
where $*$ denotes upper semicontinuous regularization, is subharmonic and satisfies
\begin{equation}\label{eq:contact}
    \widehat V_{\tau_c}\leq V,\qquad \widehat V_{\tau_c}=V\quad\text{on }S_{\tau_c},\qquad \widehat V_{\tau_c}(z)=2\tau_c\log|z|+O(1),
\end{equation}
see \cite[Prop.~4.2 and~4.5]{Hedenmalm-Makarov13}. The condition that $u\leq V$ quasi-everywhere in the cited formulation implies the pointwise inequality in \eqref{eq:obstacle} by the submean inequality and the continuity of $V$. Thus $P_c=\tfrac12\widehat V_{\tau_c}$ satisfies \eqref{eq:mass-minorant} by \eqref{eq:mass-bulk}. Since $N+|\gamma|\leq N\tau_K$, we have, for $|z|$ sufficiently large,
\[
    |z|^{2(N+|\gamma|-1)}e^{-NV(z)} \leq |z|^{-2-2N\varepsilon}.
\]
Together with the continuity of $V$ this gives $\mathcal P_{N+|\gamma|-1}\subset\mathcal A_{N,V}^2$.
\end{proof}

Next, we choose two smaller domains with a fixed mass margin. By \eqref{eq:mass-margin} and strict monotonicity of $\mathfrak M_k$, there are unique radii $0<r_{k,c}<\rho_{k,c}<R_{k,c}<R_k$ such that
\begin{equation}\label{eq:mass-radii}
    \begin{aligned}
        &\mathfrak M_k(r_{k,c}^2)=c_k+\frac\eta4,\qquad \mathfrak M_k(\rho_{k,c}^2)=c_k+\frac\eta2.
    \end{aligned}
\end{equation}
These radii depend continuously on $c$, so compactness of $K$ gives positive lower bounds for $r_{k,c}$, $\rho_{k,c}-r_{k,c}$ and $R_k-\rho_{k,c}$. Moreover, $\psi_k(\overline{D(0,\rho_{k,c})})\subset U_{k,c}$. These closed domains are therefore pairwise disjoint and contained in $\operatorname{int}S_{1+|c|}$.
\medbreak

The mass margin makes the radial tail exponentially small and allows us to correct a cutoff of the local minimizer without changing its leading Taylor coefficient.

\begin{prop}\label{prop:mass-competitor}
For $N\geq N_0$, $\gamma\in\N^m$ with $c=\gamma/N\in K$, $1\leq k\leq m$ and $0\leq s<\gamma_k$, there is $H_{k,s}\in\mathcal P_{N+|\gamma|-1}$ with
\[
    H_{k,s}(z)=(z-a_k)^s+O((z-a_k)^{s+1}),\qquad z\to a_k,
\]
such that
\begin{equation}\label{eq:mass-competitor}
    \|H_{k,s}\|_{N,V}^2 \leq\mathfrak h^{V,\psi}_{N,a_k,s}(1+Ce^{-\kappa N}).
\end{equation}
\end{prop}
\begin{proof}
For brevity, write $r=r_{k,c}$, $\rho=\rho_{k,c}$ and $\varphi_k=\psi_k^{-1}$. To estimate the error introduced by cutting off the local minimizer \eqref{eq:mass-local-model}, we first prove the uniform tail estimate
\begin{equation}\label{eq:mass-tail}
    \frac{\int_{r_{k,c}^2}^{R_k^2}x^se^{-Nv_k(x)}dx} {\int_0^{R_k^2}x^se^{-Nv_k(x)}dx} \leq Ce^{-\kappa N}.
\end{equation}
Set $x_- =\mathfrak M_k^{-1}(c_k+\eta/8)$, $x_+=r^2$ and $d=x_+-x_-\geq\eta/(8Q_k)$. The bound on $d$ follows from \eqref{eq:mass-radii} and $\mathfrak M_k'=q_k\leq Q_k$. For $f(x)=x^se^{-Nv_k(x)}$, \eqref{eq:mass-decomposition2} and $s<\gamma_k=Nc_k$ give
\[
    \frac{d}{dx}\log f(x) =\frac{s-N\mathfrak M_k(x)}x \leq-\frac{N\eta}{8R_k^2},\qquad x_-\leq x\leq R_k^2.
\]
It then follows that
\[
    \int_0^{R_k^2}f(x)dx\geq\frac d2f\big(\tfrac{x_-+x_+}{2}\big),\qquad \int_{x_+}^{R_k^2}f(x)dx \leq R_k^2 f\big(\tfrac{x_-+x_+}{2}\big)e^{-N \frac{\eta d}{16R_k^2}},
\]
leading to \eqref{eq:mass-tail}.

Take $\chi_{k,c}\in C_c^\infty(D(0,\rho))$, with $0\leq\chi_{k,c}\leq1$ and $\chi_{k,c}=1$ near $\overline{D(0,r)}$. By the uniform gaps in \eqref{eq:mass-radii}, we may assume that $\|\bar\partial\chi_{k,c}\|_\infty\leq C$. Define $\zeta=\chi_{k,c}\circ\varphi_k$, extended by zero to $\C$.

We now introduce a logarithmic singularity at $a_k$ to force the $\bar\partial$-correction to vanish to order at least $s+1$ there. The radial term in \eqref{eq:mass-log-modification} is chosen so that the normal derivative vanishes at the boundary. Set $\ell(a_k)=-\infty$ and, for $z\in\psi_k(D(0,r))\setminus\{a_k\}$, define
\begin{equation}\label{eq:mass-log-modification}
    \ell(z)=\log\frac{|\varphi_k(z)|^2}{r^2} -\frac{v_k(|\varphi_k(z)|^2)-v_k(r^2)}{\mathfrak M_k(r^2)}.
\end{equation}
Extend $\ell$ by zero outside $\psi_k(D(0,r))$. Its derivative with respect to $x=|\varphi_k(z)|^2$ is
\[
    \frac1x\left(1-\frac{\mathfrak M_k(x)}{\mathfrak M_k(r^2)}\right)\geq0, \qquad 0<x<r^2.
\]
Thus $\ell\leq0$. Both $\ell$ and its first derivatives vanish at the boundary, so the extension is $C^1$ across it. There is no boundary term in the distributional Laplacian, and we obtain
\[
    \Delta_{\rm distr}\ell =\delta_{a_k} -\frac{|\varphi_k'|^2q_k(|\varphi_k|^2)}{\mathfrak M_k(r^2)} \mathbf1_{\psi_k(D(0,r))}\,A.
\]

Let $P_c$ be as in Proposition~\ref{prop:mass-minorant} and set $\Phi=2NP_c+(s+1)\ell$. On $\psi_k(D(0,r))$ we have $2NP_c=NV$, and hence
\[
    \Delta_{\rm distr}\Phi =(s+1)\delta_{a_k} +\left(N-\frac{s+1}{\mathfrak M_k(r^2)}\right)(\Delta V)A.
\]
By \eqref{eq:mass-radii}, $s+1\leq\gamma_k=Nc_k<N\mathfrak M_k(r^2)$, so the coefficient of $\Delta V$ is positive. On the complement, $\Delta_{\rm distr}\Phi$ agrees with the positive measure $2N\Delta_{\rm distr}P_c$. Thus $\Phi$ is subharmonic on $\C$. Also, $\Phi\leq NV$, while on a neighborhood of $\operatorname{supp}\bar\partial\zeta$,
\[
    \Phi=NV,\qquad \Delta_{\rm distr}\Phi\geq N\sigma_k|\varphi_k'|^2dA.
\]
The chain rule gives
\[
    \bar\partial\zeta =((\bar\partial\chi_{k,c})\circ\varphi_k)\overline{\varphi_k'}.
\]
Apply Proposition~\ref{prop:hormander} with data $F_{k,s}\bar\partial\zeta$ and the locally bounded majorant
\[
    \frac{|F_{k,s}|^2|((\bar\partial\chi_{k,c})\circ\varphi_k)|^2}{N\sigma_k},
\]
extended by zero outside $U_k$. The factors $|\varphi_k'|^2$ cancel in \eqref{eq:horhy}. We thus obtain $u$ with $\bar\partial u=F_{k,s}\bar\partial\zeta$. The support of $\bar\partial\zeta$ lies in $\psi_k(\{w:r<|w|<\rho\})$, where $\Phi=NV$. It follows from \eqref{eq:hormander}, \eqref{eq:mass-local-model} and \eqref{eq:mass-tail} that
\begin{equation}\label{eq:mass-correction}
    \begin{aligned}
        \int_\C|u|^2e^{-\Phi}dA \leq\frac{\|\bar\partial\chi_{k,c}\|_\infty^2}{N\sigma_k} \mathfrak h^{V,\psi}_{N,a_k,s} \frac{\int_{r^2}^{R_k^2}x^se^{-Nv_k(x)}dx} {\int_0^{R_k^2}x^se^{-Nv_k(x)}dx} \leq Ce^{-\kappa N}\mathfrak h^{V,\psi}_{N,a_k,s}.
    \end{aligned}
\end{equation}

The data vanishes near $a_k$, so $u$ is holomorphic there. Since $\Phi(z)=2(s+1)\log|z-a_k|+O(1)$ as $z\to a_k$, the weighted estimate forces $u(z)=O((z-a_k)^{s+1})$: a Taylor term of order $j\leq s$ would give the divergent integral $\int_0^\epsilon t^{2j-2s-1}dt$. Hence $H_{k,s}=\zeta F_{k,s}-u$ satisfies $\bar\partial H_{k,s}=0$ and has an entire representative with the required Taylor normalization.

Outside a compact set, $H_{k,s}=-u$ and $\Phi=2NP_c$. By \eqref{eq:mass-minorant}, $\Phi(z)=2(N+|\gamma|)\log|z|+O(1)$ as $z\to\infty$. Hence \eqref{eq:mass-correction} gives
\[
    \int_{|z|>R}|H_{k,s}(z)|^2|z|^{-2(N+|\gamma|)}dA(z)<\infty
\]
for sufficiently large $R$. By angular orthogonality, the coefficient of $z^j$ in $H_{k,s}$ must vanish whenever $\int_R^\infty t^{2j-2(N+|\gamma|)+1}\,dt=\infty$, i.e. for $j\geq N+|\gamma|-1$. Thus $H_{k,s}\in\mathcal P_{N+|\gamma|-2}\subset\mathcal P_{N+|\gamma|-1}$.  Finally, $\Phi\leq NV$ and \eqref{eq:mass-local-model} give
\[
    \|H_{k,s}\|_{N,V} \leq\|\zeta F_{k,s}\|_{N,V}+\|u\|_{N,V} \leq\sqrt{\mathfrak h^{V,\psi}_{N,a_k,s}}(1+Ce^{-\kappa N}),
\]
after decreasing $\kappa$. This finishes the proof.
\end{proof}

\begin{proof}[Proof of Theorem~\ref{thm:conformal-log-norm}]
\phantomsection\label{proof:conformal-log-norm}%
Restricting the minimizer in \eqref{eq:entire-root-minimization} to $U_k$ gives the lower bound. For the upper bound we use the polynomial $H_{k,s}$ from Proposition~\ref{prop:mass-competitor}, which is admissible by Proposition~\ref{prop:mass-minorant}. Thus \eqref{eq:mass-local-norm} and \eqref{eq:mass-competitor} give
\begin{equation}\label{eq:mass-norm-comparison}
    \mathfrak h^{V,\psi}_{N,a_k,s} \leq h_{N,a_k,s}\leq\|H_{k,s}\|_{N,V}^2 \leq\mathfrak h^{V,\psi}_{N,a_k,s}(1+Ce^{-\kappa N}).
\end{equation}
Dividing by $\mathfrak h^{V,\psi}_{N,a_k,s}$ and taking logarithms gives \eqref{eq:conformal-log-norm}.
\end{proof}

The following proposition proves Theorem~\ref{thm:gram-localization}.

\begin{prop}\label{prop:mass-localization}
For $N\geq N_0$, uniformly for $\gamma\in\N^m$ with $c=\gamma/N\in K$, $1\leq k\leq m$ and $0\leq s<\gamma_k$, we have
\begin{equation}\label{eq:mass-localization}
        \|(I-\pi_{N+|\gamma|})\mathrm k^V_{N,a_k,s}\|_{N,V}^2 \leq Ce^{-\kappa N},\qquad \|\mathrm k^V_{N,a_k,s}\mathbf 1_{\C\setminus \psi_k(D(0,\rho_{k,c}))}\|_{N,V}^2 \leq Ce^{-\kappa N}.
\end{equation}
In particular,
\[
    |\log\det\mathcal G_{N,N}^{V,\gamma}| \leq Ce^{-\kappa N}.
\]
\end{prop}

\begin{proof}
Let $H_{k,s}$ be as in Proposition~\ref{prop:mass-competitor}. The difference $H_{k,s}-\sqrt{h_{N,a_k,s}}\,\mathrm k^V_{N,a_k,s}$ vanishes to order at least $s+1$ at $a_k$ and is therefore orthogonal to $\mathrm k^V_{N,a_k,s}$ by Proposition~\ref{prop:entire-root-complement}. Since $H_{k,s}\in\mathcal P_{N+|\gamma|-1}$, the best approximation property of $\pi_{N+|\gamma|}$ and \eqref{eq:mass-norm-comparison} give
\[
        \|(I-\pi_{N+|\gamma|})\mathrm k^V_{N,a_k,s}\|_{N,V}^2 \leq\Big\|\mathrm k^V_{N,a_k,s} -\frac{H_{k,s}}{\sqrt{h_{N,a_k,s}}}\Big\|_{N,V}^2\\
        =\frac{\|H_{k,s}\|_{N,V}^2}{h_{N,a_k,s}}-1 \leq Ce^{-\kappa N}.
\]

For the second estimate in \eqref{eq:mass-localization}, we apply Proposition~\ref{prop:mass-lower-bound} with $r=\rho_{k,c}$ to $\sqrt{h_{N,a_k,s}}\,\mathrm k^V_{N,a_k,s}$. Since $\rho_{k,c}>r_{k,c}$, we obtain from \eqref{eq:mass-tail} and \eqref{eq:conformal-log-norm} that
\[
    \int_{\psi_k(D(0,\rho_{k,c}))}|\mathrm k^V_{N,a_k,s}|^2e^{-NV}\,dA \geq\frac{\mathfrak h^{V,\psi}_{N,a_k,s}}{h_{N,a_k,s}} (1-Ce^{-\kappa N}) \geq 1-Ce^{-\kappa N}.
\]
The estimate follows since the root function has norm one.

It remains to estimate the Gram determinant. If $|\gamma|=0$, the determinant equals one. Otherwise, since the sets $\psi_k(D(0,\rho_{k,c}))$ are pairwise disjoint, Proposition~\ref{prop:projected-trace-norm} and \eqref{eq:mass-localization} give
\[
    \|\mathcal G_{N,N}^{V,\gamma}-I_{|\gamma|}\|_1 \leq C\bigl(|\gamma|^{3/2}e^{-\kappa N/2} +|\gamma|e^{-\kappa N}\bigr) \leq CN^{3/2}e^{-\kappa N/2},
\]
where we used $|\gamma|=N|c|=O_K(N)$. For $N$ sufficiently large, the right-hand side is at most $1/2$. The same proposition then gives
\[
    |\log\det\mathcal G_{N,N}^{V,\gamma}| \leq CN^{3/2}e^{-\kappa N/2}.
\]
Decreasing $\kappa$ gives the result.
\end{proof}

\begin{proof}[Proof of Theorem~\ref{thm:conformal-free-energy}]
\phantomsection\label{proof:conformal-free-energy}%
By Proposition~\ref{prop:mass-minorant} we may apply Theorem~\ref{thm:exact-identity} with $M=N$. Taking logarithms in \eqref{eq:main-exact-identity}, we omit the Gram determinant and replace each $h_{N,a_k,s}$ by $\mathfrak h^{V,\psi}_{N,a_k,s}$. By Theorems~\ref{thm:gram-localization} and~\ref{thm:conformal-log-norm} the total error is $O((1+|\gamma|)e^{-\kappa N})=o(1)$ uniformly for $\gamma/N\in K$, since $|\gamma|=O_K(N)$. Substituting the assumed expansion of the ratio of partition functions gives \eqref{eq:conformal-characteristic-moment}.
\end{proof}

Next, we consider general radial profiles $q_k$ and study the asymptotics of
\[
    \sum_{s=0}^{\gamma_k-1}\log\mathfrak h^{V,\psi}_{N,a_k,s},
\]
where the local norms $\mathfrak h^{V,\psi}_{N,a_k,s}$ are given by \eqref{eq:conformal-B}.

For $0\le\tau<\mathfrak M_k(R_k^2)$, set $x_{k,\tau}=\mathfrak M_k^{-1}(\tau)$. By \eqref{eq:mass-decomposition2}, $x_{k,\tau}v_k'(x_{k,\tau})=\tau$. For smooth $q_k$ and $0<u<\mathfrak M_k(R_k^2)$, set $x_u=x_{k,u}$ and
\begin{align*}
  \mathcal I_k(u)&=\int_0^{u}\big(v_k(x_{k,\tau})-\tau\log x_{k,\tau}\big)\,d\tau, \qquad \mathcal E_k(u)=\int_0^{x_{u}}q_k(x)\log q_k(x)\,dx,\\
  \mathcal F_k(u)&=-\frac1{12}\log\big(x_{u}\,q_k(x_{u})\big) -\frac18\frac{x_{u}\,q_k'(x_{u})}{q_k(x_{u})} +\frac1{12}\int_0^{x_{u}}x\Big(\frac{q_k'(x)}{q_k(x)}\Big)^2dx.
\end{align*}

\begin{proposition}\label{prop:conformal-norm-expansion}
Suppose that $q_k\in C^\infty([0,R_k^2))$ in \eqref{eq:mass-radial}. For $1\le k\le m$ the following expansions hold as $N\to\infty$.
\begin{enumerate}
\item[(i)] For every fixed $B>0$, uniformly for $c=\gamma/N\in K$ with $0\le\gamma_k\le B$, we have
\begin{align*}
  \sum_{s=0}^{\gamma_k-1}\log\mathfrak h^{V,\psi}_{N,a_k,s} &=-N\gamma_k V(a_k)+\log G(1+\gamma_k) \\
  &\quad-\frac{\gamma_k(\gamma_k+1)}2\log\big(N\Delta V(a_k)\big) +O_B(N^{-1}).
\end{align*}
\item[(ii)] Fix $c_k>0$. Uniformly for $\gamma/N\in K$ with $\gamma_k=Nc_k$, we have
\begin{align*}
  \sum_{s=0}^{\gamma_k-1}\log\mathfrak h^{V,\psi}_{N,a_k,s} &=-N^2\Big(\mathcal I_k(c_k)+c_kV(a_k)-c_k^2\log|\psi_k'(0)|\Big) -\frac{c_k}2N\log N\\
  &\quad+N\Big(c_k\log\big(\sqrt{2\pi}\,|\psi_k'(0)|\big)-\frac12\mathcal E_k(c_k)\Big) -\frac1{12}\log N\\
  &\quad+\zeta'(-1)+\mathcal F_k(c_k)+O\big(N^{-1/12}(\log N)^3\big).
\end{align*}
\end{enumerate}
\end{proposition}
\begin{proof}
Set $V_k(w)=v_k(|w|^2)$ for $|w|<R_k$. In polar coordinates,
\begin{equation}\label{eq:conformal-hard-wall}
\begin{aligned}
  \mathfrak h^{V,\psi}_{N,a_k,s}&=|\psi_k'(0)|^{2(s+1)}e^{-NV(a_k)}\,h_s,\\
  h_s&=\int_0^{R_k^2}x^se^{-Nv_k(x)}\,dx =\int_{D(0,R_k)}|w|^{2s}e^{-NV_k(w)}\,dA(w).
\end{aligned}
\end{equation}
Thus $h_s$ is the squared norm of $z^s$ for the weight $e^{-NV_k(z)}dA(z)$ with a hard wall at $|z|=R_k$, cf.\ \cite[(1.38)]{Byun-Kang-Seo23} and \cite[(1.18)]{Allard-Forrester-Lahiry-Shen25}. For (i), note that $q_k(0)=|\psi_k'(0)|^2\Delta V(a_k)$. By \eqref{eq:mass-decomposition2}, $v_k'(x)=\int_0^1q_k(tx)\,dt\ge\sigma_k$. Since $v_k(x)=q_k(0)x+O(x^2)$ at zero, we have $|v_k(x)-q_k(0)x|\le Cx^2$ on $[0,R_k^2]$. Thus $|e^{-Nv_k(x)}-e^{-Nq_k(0)x}|\le CNx^2e^{-N\sigma_k x}$. Integrating against $x^s$ and extending the integral of $x^se^{-Nq_k(0)x}$ to infinity at an exponentially small cost, we obtain, uniformly for $0\le s<\gamma_k\le B$,
\[
  h_s=\int_0^\infty x^se^{-Nq_k(0)x}\,dx+O_B(N^{-s-2}) =\frac{s!}{(Nq_k(0))^{s+1}}\bigl(1+O_B(N^{-1})\bigr).
\]
In \eqref{eq:conformal-hard-wall} the factor $|\psi_k'(0)|^{2(s+1)}$ therefore cancels. Taking logarithms and summing gives (i), since $\prod_{s=0}^{\gamma_k-1}s!=G(1+\gamma_k)$.

For (ii), fix $c_k>0$. By \eqref{eq:conformal-hard-wall}, the sum in (ii) depends on $\gamma$ only through $\gamma_k$. For $0\le\tau\le c_k$, the function $v_k(x)-\tau\log x$ has its minimum at $x_{k,\tau}$ by \eqref{eq:mass-decomposition2}. Since $\mathfrak M_k'=q_k\le Q_k$, we obtain from \eqref{eq:mass-radii}
\begin{equation}\label{eq:conformal-saddle}
  \mathfrak M_k(x_{k,\tau})=\tau\le c_k =\mathfrak M_k(r_{k,c}^2)-\frac\eta4,\qquad r_{k,c}^2-x_{k,\tau}\ge\frac{\eta}{4Q_k}.
\end{equation}
Choose $\max_{c\in K} r_{k,c}<R_{0,k}<R_k$. Extend $q_k$ from $[0,R_{0,k}^2]$ to a smooth function $\widetilde q_k$ on $[0,\infty)$ bounded below by $\sigma_k$ and constant for large $x$. Define $\widetilde v_k$ by $x\widetilde v_k'(x)=\int_0^x\widetilde q_k(t)\,dt$ and $\widetilde v_k(0)=0$. Then $\widetilde V_k(w)=\widetilde v_k(|w|^2)$ agrees with $V_k$ for $|w|\le R_{0,k}$ and has Laplacian at least $\sigma_k$ on $\C$.

Choose $\lambda>1$ so that $\lambda\max_{c\in K}r_{k,c}^2<R_{0,k}^2$. For $(v,L)=(v_k,R_k^2)$ or $(\widetilde v_k,\infty)$, set $f(x)=x^se^{-Nv(x)}$. By \eqref{eq:mass-radii}, $xv'(x)\ge c_k+\eta/4$ for $r_{k,c}^2\le x<L$. Thus $(\log f)'(x)\le -N\eta/(4x)$ for $s<\gamma_k$, whence $f(\lambda x)\le\lambda^{-N\eta/4}f(x)$ for $r_{k,c}^2\le x<L/\lambda$. It follows that
\[
  \int_{R_{0,k}^2}^L f(x)\,dx =\lambda\int_{R_{0,k}^2/\lambda}^{L/\lambda}f(\lambda x)\,dx \le \lambda^{1-\frac{N\eta}{4}}\int_0^L f(x)\,dx.
\]
The two integrands agree on $[0,R_{0,k}^2]$. Hence $\int_0^\infty x^se^{-N\widetilde v_k(x)}\,dx=h_s(1+O(e^{-\kappa N}))$ uniformly for $c\in K$ and $0\le s<\gamma_k$.

We apply \cite[Thm.~1.2(i), (1.25)]{Byun-Kang-Seo23} with $\gamma_k$ particles and the fixed potential $Q=\widetilde V_k/c_k$, so that $\gamma_k Q=N\widetilde V_k$. By \eqref{eq:conformal-saddle} the droplet $|w|^2\le x_{k,c_k}$ lies strictly inside the wall, cf.\ \cite[Rem.~2.7]{Allard-Forrester-Lahiry-Shen25}. By \cite[(1.5), (1.37)]{Byun-Kang-Seo23}, the factor $\gamma_k!$ cancels in the normalization of (1.25). Its left hand side is therefore $\sum_{s=0}^{\gamma_k-1}\log h_s$ up to an exponentially small error. With $x=|w|^2$, \cite[(1.9), (1.13), (1.22)]{Byun-Kang-Seo23} give
\[
  \gamma_k^2\,I_Q[\mu_Q]=N^2\mathcal I_k(c_k),\qquad \gamma_k\,E_Q[\mu_Q]=N\mathcal E_k(c_k)-\gamma_k\log c_k,\qquad F_Q=\mathcal F_k(c_k)+\tfrac1{12}\log c_k.
\]
Hence
\begin{align*}
  \sum_{s=0}^{\gamma_k-1}\log h_s&=-N^2\mathcal I_k(c_k)-\frac{\gamma_k}2\log N +\frac N2\big(c_k\log(2\pi)-\mathcal E_k(c_k)\big)\\
  &\quad-\frac1{12}\log N+\zeta'(-1)+\mathcal F_k(c_k)+O\big(N^{-1/12}(\log N)^3\big),
\end{align*}
and (ii) follows from \eqref{eq:conformal-hard-wall}.
\end{proof}

\subsection{Extensions}

\subsubsection{General minorant assumption}

For SrUE and TrUE we need estimates that are uniform for $M=tN$ with $t$ in a compact subset of $(0,\infty)$. For SrUE we have $\tau_V=1$, so that \eqref{eq:mass-confinement} fails. We assume directly the polynomial inclusion and the existence of a subharmonic minorant as in Proposition~\ref{prop:mass-minorant}, with a slightly weaker growth condition on the minorant at infinity.

\begin{thm}\label{thm:mass-weak-confinement}
Let $I$ be a compact subset of $(0,\infty)$ and let $a_1,\dots,a_m$ and $K$ be as in Assumption \ref{ass:charge-growth}. Fix $\eta>0$ and assume that Assumption~\ref{ass:mass-condition}(ii) holds. For $N\in\N_0$, $t\in I$ and $\gamma\in\N^m$ with $c=\gamma/N\in K$, let $M=tN$. Suppose that there exist radii $0<R_{k,t,c}<R_k$ such that the domains $U_{k,t,c}=\psi_k(D(0,R_{k,t,c}))$ are pairwise disjoint and
\[
    \int_{U_{k,t,c}}\Delta V(z)dA(z) \geq\frac{c_k}t+\eta,\qquad 1\leq k\leq m.
\]
Suppose furthermore that $\mathcal P_{N+|\gamma|-1}\subset\mathcal A_{M,V}^2$ and that there is a subharmonic function $P$ on $\C$, possibly depending on $N$, $t$ and $\gamma$, such that
\begin{equation}\label{eq:mass-weak-minorant}
    \begin{aligned}
        &P\leq\frac V2\quad\text{on }\C,\qquad P=\frac V2\quad\text{on }\bigcup_{k=1}^m U_{k,t,c},\\
        &P(z)\leq\frac{N+|\gamma|+1}M\log|z|+O(1),\quad |z|\to\infty.
    \end{aligned}
\end{equation}
Then there exist $C_{I,K},\kappa_{I,K}>0$ and $N_{I,K}\in\N_0$, depending only on $I$, $K$, $\eta$ and the data in Assumption~\ref{ass:mass-condition}\,(ii), such that for every triple $(N,t,\gamma)$ satisfying the above hypotheses with $N\geq N_{I,K}$,
\begin{equation}\label{eq:mass-weak-gram}
    |\log\det\mathcal G_{M,N}^{V,\gamma}| \leq C_{I,K}e^{-\kappa_{I,K}N}
\end{equation}
and, for $1\leq k\leq m$ and $0\leq s<\gamma_k$,
\begin{equation}\label{eq:mass-weak-log-norm}
    0\leq\log\frac{h_{M,a_k,s}}{\mathfrak h^{V,\psi}_{M,a_k,s}} \leq C_{I,K}e^{-\kappa_{I,K}N},
\end{equation}
where $\mathfrak h^{V,\psi}_{M,a_k,s}$ is given by \eqref{eq:conformal-B} with $M$ in place of $N$.
\end{thm}
\begin{proof}
Let $r_{k,t,c}$ and $\rho_{k,t,c}$ be the radii in \eqref{eq:mass-radii} with $c_k$ replaced by $c_k/t$. Since $\frac{d}{dr}\mathfrak M_k(r^2)=2rq_k(r^2)\leq 2R_kQ_k$, successive radii $0,r_{k,t,c},\rho_{k,t,c},R_{k,t,c}$ differ by at least $\eta/(8R_kQ_k)$. As $s/M<c_k/t$, \eqref{eq:mass-tail} holds uniformly with $M$ in place of $N$. In Proposition~\ref{prop:mass-competitor} take $\Phi=2MP+(s+1)\ell$ with $r=r_{k,t,c}$ in \eqref{eq:mass-log-modification}. Since $P=V/2$ on $U_{k,t,c}$ and $s+1\leq\gamma_k<M\mathfrak M_k(r^2)$, $\Phi$ is subharmonic and \eqref{eq:mass-correction} holds with $M$ in place of $N$. Near infinity $H_{k,s}=-u$ and $\Phi=2MP$. By \eqref{eq:mass-correction}, \eqref{eq:mass-weak-minorant} and angular orthogonality, all terms of degree $j\geq N+|\gamma|$ vanish since $\int_1^\infty r^{2j-2(N+|\gamma|)-1}\,dr=\infty$. This requires only integrability, so the $O(1)$ term in \eqref{eq:mass-weak-minorant} need not be uniform.

The proofs of Theorem~\ref{thm:conformal-log-norm} and Proposition~\ref{prop:mass-localization} now give the analogues of \eqref{eq:conformal-log-norm} and \eqref{eq:mass-localization} for the weight $e^{-MV}$ and the projection $\pi_{N+|\gamma|}$, with a uniform bound $Ce^{-2\kappa M}$ for some $\kappa>0$. Since $|\gamma|=O_K(N)$, Proposition~\ref{prop:projected-trace-norm} then gives
\[
    |\log\det\mathcal G_{M,N}^{V,\gamma}| \leq CN^{3/2}e^{-\kappa M}.
\]
Both estimates follow since $M\geq N\min I$.
\end{proof}

\subsubsection{General potentials}

We now use the root function expansion of Hedenmalm and Wennman \cite{Hedenmalm-Wennman20} to estimate $\log h_{M,a,s}$ when $s/M$ lies in a compact subinterval of $(0,\infty)$. This estimate does not cover the factors with $s=o(M)$ in \eqref{eq:main-exact-identity} but holds for a general class of potentials. Here $V:\mathbb C\to\mathbb R$ is $C^2$, $a\in\mathbb C$ and $\Delta V(a)>0$. 
\medbreak

Let $I\subset(0,\tau_V)$ be a compact interval. For $\tau\in I$, let
\[
 \widehat V_{\tau,a}(z)=\sup\bigl\{q(z):q\text{ is subharmonic on }\mathbb C, \ q\leq V,\quad q(\zeta)\leq\tau\log|\zeta-a|^2+O(1) \text{ as }\zeta\to a\bigr\},
\]
and define $S_{\tau,a}=\{z:\widehat V_{\tau,a}(z)=V(z)\}$. For $Q=V/2$, the envelope $\widehat Q_{\tau,a}$ in \cite[(1.2.4)]{Hedenmalm-Wennman20} equals $\tfrac12\widehat V_{\tau,a}$. Since $\tau>0$, we have $\widehat V_{\tau,a}(a)=-\infty$ and hence $a\notin S_{\tau,a}$. Let $\Omega_{\tau,a}$ be the connected component of $\mathbb C\setminus S_{\tau,a}$ containing $a$. When $\Omega_{\tau,a}$ is bounded and simply connected with Jordan boundary, let $\varphi_{\tau,a}:\Omega_{\tau,a}\to\mathbb D$ be the conformal map with $\varphi_{\tau,a}(a)=0$ and $\varphi_{\tau,a}'(a)>0$. Let $\omega_{\tau,a}$ be the harmonic measure of $\Omega_{\tau,a}$ at $a$.

Following \cite[Def.~1.6.1]{Hedenmalm-Wennman20}, we say that $V/2$ is said to be $(I,a)$-admissible if, for every $\tau\in I$, $V$ is real-analytic and strictly subharmonic in a neighborhood of $\partial S_{\tau,a}$, $\Omega_{\tau,a}$ is bounded and simply connected with a real-analytic Jordan boundary, and the domains $\Omega_{\tau,a}$ form a smooth flow as $\tau$ varies in $I$. Take $\delta>0$ with $\sup I+\delta<\tau_V$. For $s/M\in I$ and $|z|$ sufficiently large, $|z|^{2s}e^{-MV(z)}\leq |z|^{-2M\delta}$. Thus $\mathcal P_s\subset\mathcal A_{M,V}^2$ for $M\delta>1$, so that $h_{M,a,s}$ is defined.

Under these assumptions, $\widehat V_{\tau,a}$ is $C^{1,1}$ away from $a$ and harmonic on $\Omega_{\tau,a}\setminus\{a\}$, and $\widehat V_{\tau,a}(z)-\tau\log|z-a|^2$ extends harmonically across $a$; see \cite[Prop.~2.1.1]{Hedenmalm-Wennman20}. The nonnegative function $V-\widehat V_{\tau,a}$ vanishes on $\partial\Omega_{\tau,a}$, so its gradient also vanishes there. In $\Omega_{\tau,a}$ we have $\Delta_{\rm distr}\widehat V_{\tau,a}=\tau\delta_a$ in the sense of distributions. Green's formula now gives
\begin{equation}
 \int_{\Omega_{\tau,a}}u\,\Delta V\,dA=\tau u(a) \label{eq:general-quadrature}
\end{equation}
for every function $u$ harmonic in a neighborhood of $\overline{\Omega_{\tau,a}}$. With $u=1$, the domain $\Omega_{\tau,a}$ has background mass $\int_{\Omega_{\tau,a}}\Delta V\,dA=\tau$.
\begin{proposition}\label{prop:general-root-norm}
Let $I\subset(0,\tau_V)$ be a compact interval, and suppose that $V/2$ is $(I,a)$-admissible. Then, as $M\to\infty$, uniformly for integers $s$ with $\tau=s/M\in I$,
\begin{equation}\label{eq:general-root-expansion}
\begin{aligned}
  \log h_{M,a,s}={}&-\frac12\log M-M\int V\,d\omega_{\tau,a}\\
  &-(2s+1)\log\varphi_{\tau,a}'(a) -\frac12\int\log\frac{\Delta V}{2\pi}\,d\omega_{\tau,a}+O(M^{-1}).
\end{aligned}
\end{equation}
\end{proposition}
\begin{proof}
For $Q=V/2$ and $m=M$, the root function of order $s$ at $a$ in \cite{Hedenmalm-Wennman20} is $\mathrm k^V_{M,a,s}$. By Definition~\ref{def:general-root-function}, its leading Taylor coefficient at $a$ is $h_{M,a,s}^{-1/2}$. Let $\mathcal Q_{\tau,a}$ be holomorphic in a neighborhood of $\overline{\Omega_{\tau,a}}$, real at $a$, and such that $\operatorname{Re}\mathcal Q_{\tau,a}=V/2$ on $\partial\Omega_{\tau,a}$. In the expansion of $\mathrm k^V_{M,a,s}$ in \cite[Thm.~1.6.2]{Hedenmalm-Wennman20}, the factor $\varphi_{\tau,a}'(z)^{\frac{1}{2}}\varphi_{\tau,a}(z)^s$ has leading coefficient $\varphi_{\tau,a}'(a)^{s+\frac{1}{2}}$ at $a$. Comparing coefficients of $(z-a)^s$, we obtain
\[
 h_{M,a,s}^{-1/2}=M^{\frac{1}{4}}\varphi_{\tau,a}'(a)^{s+\frac{1}{2}}e^{M\mathcal Q_{\tau,a}(a)} \bigl(\mathcal{B}_{0,\tau,a}(a)+O(M^{-1})\bigr),
\]
uniformly for $\tau\in I$. Here $\mathcal{B}_{0,\tau,a}$ is holomorphic and zero-free on $\overline{\Omega_{\tau,a}}$, $\mathcal{B}_{0,\tau,a}(a)>0$, and $|\mathcal{B}_{0,\tau,a}|=(\Delta V/(2\pi))^{\frac{1}{4}}$ on $\partial\Omega_{\tau,a}$. By harmonicity, $\mathcal Q_{\tau,a}(a)$ and $\log\mathcal{B}_{0,\tau,a}(a)$ are the averages of $V/2$ and $\frac14\log\frac{\Delta V}{2\pi}$, respectively, with respect to $\omega_{\tau,a}$. Since $\Delta V$ is positive on the compact set $\bigcup_{\tau\in I}\partial\Omega_{\tau,a}$, we have $\inf_{\tau\in I}\mathcal{B}_{0,\tau,a}(a)>0$. Taking logarithms then finishes the proof.
\end{proof}

\section{Ratios of partition functions} \label{sec:op-asymptotics}

By \eqref{eq:general-unperturbed-partition}, for $n\in\N$,
\begin{equation}\label{eq:ratio-as-sum}
\log\frac{Z^V_{N,N+n}}{Z^V_{N,N}}=\sum_{j=N}^{N+n-1}\log h^V_{N,j}.
\end{equation}
We use the asymptotics of planar orthogonal polynomials due to Hedenmalm and Wennman \cite{Hedenmalm-Wennman21,Hedenmalm-Wennman24}. The squared norms $h^V_{N,j}$ are obtained from the leading coefficients of the orthonormal polynomials at infinity, just as $h_{M,a,s}$ is obtained from the leading Taylor coefficient of the root function at $a$ in Proposition~\ref{prop:general-root-norm}.
\medbreak

Throughout this section, $V\in C^2(\C)$. For $0<\tau<\tau_V$, let $\Omega_{\tau,\infty}$ be the component of $\widehat{\mathbb C}\setminus S_\tau$ containing $\infty$, and let $\Gamma_\tau=\partial\Omega_{\tau,\infty}$ be the outer boundary of $S_\tau$. If $S_\tau$ is connected, then $\Omega_{\tau,\infty}$ is simply connected. We then let $\varphi_\tau\colon\Omega_{\tau,\infty}\to\widehat{\mathbb C}\setminus\overline{\mathbb D}$ be the conformal map with $\varphi_\tau(\infty)=\infty$ and $\varphi_\tau'(\infty)=\lim_{z\to\infty}\varphi_\tau(z)/z>0$, so that $\operatorname{cap}(S_\tau)=1/\varphi_\tau'(\infty)$, and we let $\omega_\tau$ be the harmonic measure of $\Omega_{\tau,\infty}$ at infinity. With $\widehat V_\tau$ as in \eqref{eq:obstacle} for $\tau_c=\tau$, define
\[
\ell_\tau=\lim_{z\to\infty}\bigl(\widehat V_\tau(z)-2\tau\log|z|\bigr).
\]

Let $I\subset(0,\tau_V)$ be a compact interval. We call $V$ \emph{$I$-admissible} if the assumptions on $S_\tau$, $\Gamma_\tau$ and $V$ in Theorem~\ref{thm:unperturbed-ratio} hold for every $\tau\in I$. Since the regularity assumptions concern only the outer boundary, $S_\tau$ may have holes, see also \cite[Thm.~3.4 and Rem.~3.2]{Byun-Yang-Yoo26}. The condition $S_\tau=\{\widehat V_\tau=V\}$ excludes the presence of outposts, which may affect the constant term in the expansion.

For $\tau\in I$, define
\begin{equation}\label{eq:alpha-beta}
\begin{aligned}
\alpha(\tau)&=-\int V\,d\omega_\tau-2\tau\log\varphi_\tau'(\infty),\\
\beta_0(\tau)&=\frac12\log(2\pi)-\log\varphi_\tau'(\infty) -\frac12\int\log\Delta V\,d\omega_\tau .
\end{aligned}
\end{equation}
The outer boundaries $\Gamma_\tau$ deform real-analytically with $\tau$, see \cite[Sect.~2.3]{Hedenmalm-Wennman21} and \cite[Sect.~3.2]{Ameur-Cronvall23}. In particular, $\alpha$ and $\beta_0$ are smooth on $I$.

\begin{proposition}\label{prop:normHW}
Let $I\subset(0,\tau_V)$ be a compact interval and suppose that $V$ is $I$-admissible. There exists a continuous function $\beta_1$ on $I$ such that, as $M\to\infty$,
\begin{equation}\label{eq:norm-expansion-infinity}
    \log h^V_{M,j} =M\alpha(\tau)-\frac12\log M+\beta_0(\tau) +\frac{\beta_1(\tau)}{M}+O(M^{-2}), \qquad \tau=\frac jM,
\end{equation}
uniformly for integers $j$ with $j/M\in I$.
\end{proposition}

\begin{proof}
Set $\tau_+=\max I$, $Q=V/(2\tau_+)$ and $L=\tau_+M$. Then $e^{-2LQ}=e^{-MV}$,
\[
    \liminf_{|z|\to\infty}\frac{Q(z)}{\log|z|}=\frac{\tau_V}{\tau_+}>1 \qquad \frac{\tau}{\tau_+}\in I/\tau_+\subset(0,1].
\]
In the notation of \cite[Sect.~2.5]{Hedenmalm-Wennman24}, $\check Q_{\tau/\tau_+}=\widehat V_\tau/(2\tau_+)$, so that the coincidence set is $S_\tau$.

Set $P_{L,j}=p^V_{M,j}/(h^V_{M,j})^{\frac{1}{2}}$. We divide the expansion of $|P_{L,j}(z)|^2$ in \cite[Cor.~8.3 and Rem.~8.4(b)]{Hedenmalm-Wennman24} by $|z|^{2j}$ and let $z\to\infty$. Since $2L\check Q_{\tau/\tau_+}=M\widehat V_\tau$ and $j=M\tau$, we obtain
\begin{equation}\label{eq:leading-coefficient}
    \log h^V_{M,j} =-M\ell_\tau-\frac12\log L-2h_{L,\tau}^\approx(\infty) +O(e^{-\delta\sqrt L})
\end{equation}
for some $\delta>0$, uniformly for $\tau\in I$.

With the normalization in \cite[Eq.~(7.9)--(7.11)]{Hedenmalm-Wennman24}, the leading term of $h_{L,\tau}^\approx$ on $\Gamma_\tau$ is
\[
    \frac12\log|\varphi_\tau'|+\frac14\log\frac{\Delta V}{2\pi \tau_+}.
\]
Indeed, the exterior normal derivatives of $\log|\varphi_\tau|$ and $\sqrt{Q-\check Q_{\tau/\tau_+}}$ on $\Gamma_\tau$ are $|\varphi_\tau'|$ and $\sqrt{2\Delta Q}$, respectively. Since $h_{L,\tau}^\approx$ is bounded and harmonic on $\Omega_{\tau,\infty}$, \cite[Lem.~7.3]{Hedenmalm-Wennman24} gives
\[
    h_{L,\tau}^\approx(\infty) =\frac12\log\varphi_\tau'(\infty) +\frac14\int\log\frac{\Delta V}{2\pi \tau_+}\,d\omega_\tau +\frac{H_1(\tau)}{L}+O(L^{-2}),
\]
where $H_1(\tau)$ is the coefficient of $L^{-1}$ at infinity. The expansion is uniform on $I$ since the curves $\Gamma_\tau$ vary real-analytically and $\Delta V$ is bounded away from zero on their union.

The bounded harmonic function $\widehat V_\tau-2\tau\log|\varphi_\tau|$ on $\Omega_{\tau,\infty}$ has boundary values $V$. Evaluating at infinity gives $\ell_\tau=-\alpha(\tau)$ by \eqref{eq:alpha-beta}. Substitution in \eqref{eq:leading-coefficient} with $L=\tau_+M$ gives \eqref{eq:norm-expansion-infinity} with $\beta_1(\tau)=-2H_1(\tau)/\tau_+$. Finally, with $M=j/\tau$, the continuous functions
\[
    \tau\mapsto M\left(\log h^V_{M,j}-M\alpha(\tau) +\frac12\log M-\beta_0(\tau)\right)
\]
converge uniformly to $\beta_1$ on $I$ as $j\to\infty$. Hence $\beta_1$ is continuous.
\end{proof}

Theorem~\ref{thm:unperturbed-ratio} is the case $n=|\gamma|$ of the following proposition.

\begin{proposition}\label{prop:unpt}
Let $1<\tau_+<\tau_V$ and suppose that $V$ is $[1,\tau_+]$-admissible. For $1\le t\le\tau_+$, define
\[
\mathcal A(t)=I_1(\mu_1)-t^2I_t(\mu_t),\qquad \mathcal B(t)=\frac{t-1}{2}\log(2\pi) -\frac12\int_{S_t\setminus S_1}\Delta V\log\Delta V\,dA,
\]
and, with $\beta_1$ as in Proposition~\ref{prop:normHW},
\begin{equation}\label{eq:C}
    \mathcal C(t)=\int_1^t\beta_1(\tau)\,d\tau-\frac{\beta_0(t)-\beta_0(1)}2 +\frac{\alpha'(t)-\alpha'(1)}{12}.
\end{equation}

As $N\to\infty$, uniformly for integers $0\le n\le(\tau_+-1)N$, with $t=1+n/N$,
\begin{equation}\label{eq:unperturbed-ratio}
    \log\frac{Z^V_{N,N+n}}{Z^V_{N,N}} =N^2\mathcal A(t)+N\mathcal B(t)-\frac n2\log N +\mathcal C(t)+\frac nN o(1).
\end{equation}
Moreover, in the same range of $n$,
\begin{equation}\label{eq:unperturbed-ratio-fixed}
\log\frac{Z^V_{N,N+n}}{Z^V_{N,N}} =n\Bigl(-N\ell_1-\frac12\log N+\beta_0(1)\Bigr)+n(n-1)\log\operatorname{cap}(S_1) +O\Bigl(\frac{n^3}{N}\Bigr),
\end{equation}
where $\beta_0(1)=\frac12\log(2\pi)+\log\operatorname{cap}(S_1) -\frac12\int\log\Delta V\,d\omega_1$.
\end{proposition}

\begin{proof}
By \eqref{eq:ratio-as-sum} and Proposition~\ref{prop:normHW} with $M=N$,
\[
\log\frac{Z^V_{N,N+n}}{Z^V_{N,N}}=\sum_{j=N}^{N+n-1} \Bigl(N\alpha\bigl(\tfrac jN\bigr)+\beta_0\bigl(\tfrac jN\bigr) +\frac1N\beta_1\bigl(\tfrac jN\bigr)\Bigr)-\frac n2\log N +O\Bigl(\frac n{N^2}\Bigr).
\]
For $f\in C^4([1,\tau_+])$, the Euler--Maclaurin formula~\cite[Thm.~2.2]{Ameur-Charlier-Cronvall26}, see also~\cite[Eq.~(2.10.1)]{DLMF}, gives
\begin{equation}\label{eq:EM}
\sum_{j=N}^{N+n-1}f\bigl(\tfrac jN\bigr)=N\int_1^tf(\tau)\,d\tau-\frac{f(t)-f(1)}2 +\frac{f'(t)-f'(1)}{12N}+O\Bigl(\frac n{N^3}\|f'''\|_\infty\Bigr).
\end{equation}
We apply \eqref{eq:EM} to $f=N\alpha+\beta_0$. The remainder and the term $(\beta_0'(t)-\beta_0'(1))/(12N)$ are both $O(n/N^2)$. Writing $W_{\beta_1}$ for the modulus of continuity of $\beta_1$ on $[1,\tau_+]$, we have
\[
    \left|\frac1N\sum_{j=N}^{N+n-1}\beta_1\bigl(\tfrac jN\bigr) -\int_1^t\beta_1(\tau)\,d\tau\right| \leq\frac nNW_{\beta_1}(1/N)=\frac nN o(1).
\]
This gives \eqref{eq:unperturbed-ratio} with
\begin{equation}\label{eq:A-B-integrals}
\mathcal A(t)=\int_1^t\alpha(\tau)\,d\tau,\qquad \mathcal B(t)=\int_1^t\beta_0(\tau)\,d\tau-\frac{\alpha(t)-\alpha(1)}2 .
\end{equation}

It remains to identify the integrals in \eqref{eq:A-B-integrals}. Recall from the proof of Proposition~\ref{prop:normHW} that $\alpha(\tau)=-\ell_\tau$. The measures $\tau\mu_\tau=\Delta V\,\mathbf 1_{S_\tau}dA$ grow according to $\frac{d}{d\tau}(\tau\mu_\tau)=\omega_\tau$, see~\cite{Hedenmalm-Makarov13}, which remains to hold even in the presence of holes. Here $\omega_\tau$ is carried by $\Gamma_\tau\subset S_\tau$, where $2\int\log\frac1{|z-w|}\,\tau\,d\mu_\tau(w)+V(z)=\ell_\tau$, and $\partial_\tau\widehat V_\tau=2\log|\varphi_\tau|$ on $\Omega_{\tau,\infty}$. This gives
\[
\frac{d}{d\tau}\bigl(\tau^2I_\tau(\mu_\tau)\bigr)=\ell_\tau,\qquad \frac{d\ell_\tau}{d\tau}=2\log\varphi_\tau'(\infty).
\]
Hence $\int_1^t\alpha(\tau)\,d\tau=I_1(\mu_1)-t^2I_t(\mu_t)$ and $-\log\varphi_\tau'(\infty)=\alpha'(\tau)/2$, so the term $(\alpha(t)-\alpha(1))/2$ in~\eqref{eq:A-B-integrals} cancels. Moreover, $\int_1^t\int\log\Delta V\,d\omega_\tau\,d\tau =\int_{S_t\setminus S_1}\Delta V\log\Delta V\,dA$. This identifies $\mathcal A$ and $\mathcal B$.

Finally, by \eqref{eq:A-B-integrals},
\[
    \mathcal A'(1)=-\ell_1,\qquad \mathcal A''(1)=2\log\operatorname{cap}(S_1),\qquad \mathcal B'(1)=\beta_0(1)-\log\operatorname{cap}(S_1).
\]
Expanding $\mathcal A$ to second order and $\mathcal B$ to first order at $1$ in \eqref{eq:unperturbed-ratio} gives \eqref{eq:unperturbed-ratio-fixed}, since $\mathcal C(t)=O(t-1)$ as $t\to 1$.
\end{proof}

In terms of capacities,
\[
\mathcal C(t)=\int_1^t\beta_1(\tau)\,d\tau-\frac13\log\frac{\operatorname{cap}(S_t)}{\operatorname{cap}(S_1)} +\frac14\int\log\Delta V\,d(\omega_t-\omega_1),
\]
where $\beta_1$ is the coefficient of $M^{-1}$ in \eqref{eq:norm-expansion-infinity}.
\medbreak
The error in \eqref{eq:unperturbed-ratio-fixed} is $O(N^{-1})$ for bounded $n$ and $o(1)$ for $n=o(N^{1/3})$. More generally, if $n=O(N^\theta)$ with $0<\theta<1$, Taylor expansion in \eqref{eq:unperturbed-ratio} gives
\[
\log\frac{Z^V_{N,N+n}}{Z^V_{N,N}} =\sum_{1\le k\le\frac{2}{1-\theta}}\frac{\mathcal A^{(k)}(1)}{k!}\,\frac{n^k}{N^{k-2}} +\sum_{1\le k\le\frac{1}{1-\theta}}\frac{\mathcal B^{(k)}(1)}{k!}\,\frac{n^k}{N^{k-1}} -\frac n2\log N+o(1),
\]
where $\mathcal A^{(k)}(1)=\alpha^{(k-1)}(1)$ and $\mathcal B^{(k)}(1)=\beta_0^{(k-1)}(1)-\frac12\alpha^{(k)}(1)$. For $\theta<1/3$ we recover the terms in \eqref{eq:unperturbed-ratio-fixed}. For $\theta=1/3$ the additional term is $\alpha''(1)n^3/(6N)=O(1)$. The contribution of $\mathcal C(t)$ is $o(1)$ whenever $n=o(N)$.
\medbreak

We conclude this section by specializing the exact identity to bounded integer intensities.

\begin{cor}\label{cor:bounded-integer-moments}
Suppose that $V$ is $[1,\tau_+]$-admissible for some $1<\tau_+<\tau_V$. Let $a_1,\ldots,a_m\in\operatorname{int}S_1$ be fixed and distinct. We impose Assumption~\ref{ass:mass-condition}\,(ii) with $q_k\in C^\infty([0,R_k^2))$ for every $k$. Fix $B>0$. Then, as $N\to\infty$, uniformly for $\gamma\in\N^m$ with $\gamma_k\le B$ for all $k$, we have
\[
\begin{aligned}
        \E_{N,N}^V\Bigl[\prod_{k=1}^m |\det(a_kI_N-\mathsf M)|^{2\gamma_k}\Bigr]=e^{2N\sum_{k=1}^m\gamma_k \int_{\C}\log|a_k-z|d\mu_1(z)} N^{\frac12\sum_k\gamma_k^2} \mathcal C_{a,\gamma}^V\bigl(1+O_B(N^{-1})\bigr),
    \end{aligned}
\]
where
\[
\begin{aligned}
        \mathcal C_{a,\gamma}^V =(2\pi)^{\frac{|\gamma|}{2}}\operatorname{cap}(S_1)^{|\gamma|^2} e^{-\frac{|\gamma|}{2}\int_{\Gamma_1}\log\Delta V\,d\omega_1}\prod_{k=1}^m \frac{(\Delta V(a_k))^{\frac{\gamma_k(\gamma_k+1)}{2}}} {G(1+\gamma_k)}\prod_{k<l}|a_k-a_l|^{-2\gamma_k\gamma_l}.
    \end{aligned}
\]
\end{cor}
\begin{proof}
Take $0<r_k<R_k$ so that the domains $\psi_k(D(0,r_k))$ have pairwise disjoint closures in $\operatorname{int}S_1$. Take $\delta>0$ such that $1+m\delta<\tau_+$ and $2\delta<\min_k\mathfrak M_k(r_k^2)$. For $K=[0,\delta]^m$ we have $1+\max_{c\in K}|c|=1+m\delta<\tau_+<\tau_V$, so that \eqref{eq:mass-confinement} holds. Since $S_1\subset S_\tau$ for $1\le\tau\le\tau_+$ by the growth formula in the proof of Proposition~\ref{prop:unpt}, Assumption~\ref{ass:mass-condition} holds with $R_{k,c}=r_k$ and $\eta=\delta$. For $N\ge B/\delta$ we have $\gamma/N\in K$.

Since $|\gamma|$ takes only finitely many values, \eqref{eq:unperturbed-ratio-fixed} holds uniformly with error $O_B(N^{-1})$. The two terms involving the logarithmic capacity in \eqref{eq:unperturbed-ratio-fixed} add up to $|\gamma|^2\log\operatorname{cap}(S_1)$. The equilibrium condition at $a_k$ gives $V(a_k)-\ell_1=2\int_{\C}\log|a_k-z|\,d\mu_1(z)$. We now substitute \eqref{eq:unperturbed-ratio-fixed} and Proposition~\ref{prop:conformal-norm-expansion}\,(i) into the logarithm of \eqref{eq:main-exact-identity}, using Theorems~\ref{thm:gram-localization} and~\ref{thm:conformal-log-norm}. The coefficient of $\log N$ is
\[
    \frac12\sum_{k=1}^m\gamma_k(\gamma_k+1)-\frac{|\gamma|}2 =\frac12\sum_{k=1}^m\gamma_k^2.
\]
Collecting the constant terms and exponentiating gives the result.
\end{proof}

\section{Proofs for GinUE, SrUE and TrUE}\label{sec:examples}

For GinUE, we will apply Theorem~\ref{thm:gram-localization} together with with Proposition~\ref{prop:hele-shaw-mass-condition}. For SrUE and TrUE, we will use Theorem~\ref{thm:mass-weak-confinement}. We will show that for a radial potential and $a\neq0$, the root functions $\mathrm k_{M,a,s}^V$ can be given in terms of the orthogonal polynomials for a discrete weight. For GinUE, SrUE and TrUE, these are the Charlier, Krawtchouk and Meixner polynomials, respectively.
\medbreak

Let $d\in\N\cup\{\infty\}$ and let $w(j)>0$, $0\leq j\leq d$, be a discrete weight with finite polynomial moments. We denote the corresponding monic orthogonal polynomials by $p_s(x)=x^s+\dots$ and their squared norms by $\widehat{h}_s>0$, so that
\begin{equation}\label{eq:radial-root-discrete-orthogonality}
    \sum_{j=0}^dp_s(j)p_t(j)w(j)=\widehat{h}_s\delta_{st}, \qquad 0\leq s,t\leq d.
\end{equation}

\begin{prop}\label{prop:radial-root-discrete-expansion}
Let $M>0$ and let $V(z)=v(|z|^2)$. Assume that $(z^j)_{j=0}^d$ is an orthogonal basis of $\mathcal A_{M,V}^2$, where $d\in\N\cup\{\infty\}$. For $a=0$ and $s\in\N$ with $s\leq d$ we have
\[
  \mathrm k_{M,0,s}^V(z)=\frac{z^s}{\|z^s\|_{M,V}}, \qquad h_{M,0,s}=\|z^s\|_{M,V}^2.
\]
For $a\in\C\setminus\{0\}$, define
\begin{equation}\label{eq:radial-root-discrete-weight}
    w_{M,a}^{V}(j)=\frac{|a|^{2j}}{\|z^j\|_{M,V}^2},\qquad j\in\{0,\dots,d\},
\end{equation}
and take $w=w_{M,a}^{V}$ in \eqref{eq:radial-root-discrete-orthogonality}. Then, for $0\leq s\leq d$,
\begin{equation}\label{eq:radial-root-discrete-expansion}
    \mathrm k_{M,a,s}^V(z) = \frac{e^{is\,\rm{arg}\,a}}{\widehat{h}_s^{\frac{1}{2}}} \sum_{j=0}^dp_s(j)\frac{(\overline a z)^j}{\|z^j\|_{M,V}^2}, \qquad h_{M,a,s}=\frac{(s!)^2|a|^{2s}}{\widehat h_s}.
\end{equation}
For $d=\infty$, the series converges locally uniformly on $\C$.
\end{prop}
\begin{proof}
For $a=0$, every admissible $f$ in \eqref{eq:entire-root-minimization} satisfies $f(z)-z^s=O(z^{s+1})$ as $z\to0$. Angular integration gives
\[
  \|f\|_{M,V}^2=\|z^s\|_{M,V}^2+\|f-z^s\|_{M,V}^2,
\]
so that $z^s$ is the unique minimizer, and \eqref{eq:general-root-normalization} gives the stated root function.

Suppose now that $a\neq0$. Set $P_s(j)=\langle(z/a)^j,\mathrm k_{M,a,s}^V\rangle_{M,V}$. By Parseval's identity in the monomial basis and Proposition~\ref{prop:entire-root-complement}, we have
\[
  \sum_{j=0}^d\overline{P_s(j)}P_t(j)w_{M,a}^{V}(j) =\langle\mathrm k_{M,a,s}^V,\mathrm k_{M,a,t}^V\rangle_{M,V} =\delta_{st},
\]
On the other hand, by \eqref{eq:entire-root-reproducing}, $\langle(z-a)^r,\mathrm k_{M,a,s}^V\rangle_{M,V}=\sqrt{h_{M,a,s}}\,\delta_{rs}$ for $s\leq r\leq d$, and thus after expanding $(z/a)^j=(1+(z-a)/a)^j$, we obtain
\[
    P_s(j)=\sum_{r=0}^s\binom jr \frac{\langle(z-a)^r,\mathrm k_{M,a,s}^V\rangle_{M,V}} {\overline a^{\,r}}.
\]
Hence $P_s$ is a polynomial of degree $s$ in $j$ with leading coefficient $\sqrt{h_{M,a,s}}/(s!\,\overline a^{\,s})$. Comparing leading coefficients and using \eqref{eq:radial-root-discrete-orthogonality}, we obtain
\[
    P_s=\frac{e^{is\,\rm{arg}\,a}}{\widehat{h}_s^{\frac{1}{2}}}\,p_s, \qquad h_{M,a,s}=\frac{(s!)^2|a|^{2s}}{\widehat{h}_s},
\]
which leads to the desired result.
\end{proof}

\subsection{GinUE}\label{sec:ginue}

\begin{prop}\label{prop:ginue-root-functions}
Let $M,\sigma>0$ and $V(z)=|z|^2$. For $a\in\C$ and $s\in\N$,
\begin{equation}\label{eq:ginue-root-functions}
    \mathrm k_{M,a,s}^V(z) =\left(\frac{M^{s+1}}{s!}\right)^{1/2} (z-a)^s e^{M(z\overline a-|a|^2/2)},\qquad h_{M,a,s}=\frac{s!}{M^{s+1}}e^{-M|a|^2}.
\end{equation}
\end{prop}
\begin{proof}
The squared monomial norms are $\|z^j\|_{M,V}^2=j!/M^{j+1}$. For $a=0$, Proposition~\ref{prop:radial-root-discrete-expansion} gives \eqref{eq:ginue-root-functions}. For $a\neq0$, the orthogonality weight $w_{M,a}^{V}$ in Proposition~\ref{prop:radial-root-discrete-expansion} is a Charlier weight. Set $\lambda=M|a|^2$, then, by \cite[Tables~18.19.1 and~18.19.2]{DLMF},
\[
    w_{M,a}^{V}(j)=\frac{M\lambda^j}{j!},\qquad p_s(j)=(-\lambda)^s C_s(j;\lambda),\qquad \widehat{h}_s=Me^\lambda\lambda^s s!.
\]
By the Charlier generating function \cite[Eq.~(18.23.5)]{DLMF} and the symmetry $C_s(j;\lambda)=C_j(s;\lambda)$,
\[
    \sum_{j=0}^\infty C_s(j;\lambda)\frac{t^j}{j!} =e^t(1-t/\lambda)^s.
\]
Taking $t=M\overline a z$ and using \eqref{eq:radial-root-discrete-expansion} then yields \eqref{eq:ginue-root-functions}.
\end{proof}

\begin{proof}[Proof of Theorem~\ref{thm:gue-free-energy}]
\phantomsection\label{proof:gue-free-energy}%
By \eqref{eq:general-unperturbed-partition},
\[
    \frac{Z^V_{N,N+|\gamma|}}{Z^V_{N,N}} =\prod_{j=N}^{N+|\gamma|-1}\frac{j!}{N^{j+1}} =\frac{G(N+|\gamma|+1)} {N^{N|\gamma|+|\gamma|(|\gamma|+1)/2}G(N+1)}.
\]
Substituting this expression and the norms in \eqref{eq:ginue-root-functions} with $M=N$ into \eqref{eq:main-exact-identity} gives \eqref{eq:gue-microscopic-free-energy} with
\[
    1+\vartheta_N(c)=\det\mathcal G_{N,N}^{V,\gamma}.
\]
Here we used $\prod_{s=0}^{\gamma_k-1}s!=G(\gamma_k+1)$ and $|\gamma|^2-\sum_k\gamma_k^2=2\sum_{k<l}\gamma_k\gamma_l$. By Proposition~\ref{prop:hele-shaw-mass-condition}, Assumption~\ref{ass:mass-condition} holds. The estimate for $\vartheta_N(c)$ now follows from Theorem~\ref{thm:gram-localization}.
\end{proof}

\begin{proof}[Proof of Theorem~\ref{thm:ginue-free-energy}]
\phantomsection\label{proof:ginue-free-energy}%
Since $K$ is a compact subset of $(0,\infty)^m$, we have, uniformly for $c\in K$ and $x\in\{1+|c|,c_1,\dots,c_m\}$,
\[
    \log G(Nx+1) =\frac{N^2x^2}{2}\Bigl(\log(Nx)-\frac32\Bigr) +\frac{Nx}{2}\log(2\pi)-\frac1{12}\log(Nx) +\zeta'(-1)+O_K(N^{-2}),
\]
see \cite[Eq.~(5.11.1) and~(5.17.5)--(5.17.7)]{DLMF}. We substitute this expansion into the logarithm of \eqref{eq:gue-ins-part-fun}. The terms of order $N^2\log N$ cancel since
\[
    \frac12\Bigl((1+|c|)^2-\sum_{k=1}^m c_k^2\Bigr) =\frac12+|c|+\sum_{k<l}c_kc_l.
\]
Collecting the remaining terms gives \eqref{eq:gue-free-energy}, since $\log(1+\vartheta_N(c))=O_K(e^{-\kappa_K N})$.
\end{proof}

For GinUE we evaluate the integral in \eqref{eq:root-leakage} over the exterior of a disc centered at $a$. For $V(z)=|z|^2$ and $M=N$, \eqref{eq:ginue-root-functions} gives
\[
  \bigl|\mathrm{k}^V_{N,a,s}(z)\bigr|^2e^{-N|z|^2}=\frac{N^{s+1}}{s!}\,|z-a|^{2s}e^{-N|z-a|^2}.
\]
Let $X_{\mathfrak m}$ be a Poisson random variable of mean $N\mathfrak m$, where $\mathfrak m>0$ is the background mass of the disc. Using polar coordinates with $y=N|z-a|^2$ and the incomplete gamma identities \cite[Eqs.~(8.4.9)--(8.4.11)]{DLMF}, we obtain
\begin{align}
  \int_{\mathbb C\setminus D(a,\sqrt{\mathfrak m})}\bigl|\mathrm{k}^V_{N,a,s}\bigr|^2e^{-N|z|^2}\,dA &=\frac{1}{s!}\int_{N\mathfrak m}^{\infty}y^se^{-y}\,dy=\mathbb P(X_{\mathfrak m}\leq s),\label{eq:examples-root-tail}\\
  \frac{1}{\|z^j\|_{N,V}^2}\int_{D(0,\sqrt{\mathfrak m})}|z^j|^2e^{-N|z|^2}\,dA &=\frac{1}{j!}\int_{0}^{N\mathfrak m}y^je^{-y}\,dy=\mathbb P(X_{\mathfrak m}>j).\label{eq:examples-monomial-tail}
\end{align}
The second identity follows from the first with $a=0$ and $s=j$ by taking the complement. Fix $0<\delta<1$. For $\mathfrak m=c_k+\delta$ and $s<\gamma_k$, the threshold in \eqref{eq:examples-root-tail} lies at least $N\delta$ below the mean. For $\mathfrak m=1+|c|-\delta$ and $j\geq N+|\gamma|$, the threshold in \eqref{eq:examples-monomial-tail} lies at least $N\delta$ above it. Both tails are therefore exponentially small, uniformly for $c\in K$. Indeed, for bounded $\mathfrak m>0$ and any fixed $\delta>0$, the Chernoff bound gives
\begin{equation}\label{eq:examples-comparison}
\mathbb P\bigl(|X_{\mathfrak m}-N\mathfrak m|\geq N\delta\bigr) \leq 2e^{-\kappa N},
\end{equation}
for some $\kappa>0$, since $\log\E e^{v(X_{\mathfrak m}-N\mathfrak m)} =N\mathfrak m(e^v-1-v)=O(Nv^2)$ as $v\to0$.

\subsection{SrUE}\label{sec:srue}

\begin{prop}\label{prop:srue-root-functions}
Let $M\in\N$ with $M\geq2$ and $V(z)=\log(1+|z|^2)$. Then $\mathcal A_{M,V}^2=\mathcal P_{M-2}$, and for $a\in\C$ and $s\in\{0,\dots,M-2\}$,
\begin{equation}\label{eq:srue-root-functions}
    \mathrm k_{M,a,s}^V(z) =\frac{(z-a)^s}{\sqrt{h_{M,a,s}}} \left(\frac{1+\overline a z}{1+|a|^2}\right)^{M-s-2},\qquad h_{M,a,s} =\frac{s!(M-s-2)!}{(M-1)!}(1+|a|^2)^{2s-M+2}.
\end{equation}
\end{prop}
\begin{proof}
Set $d=M-2$. The beta integral gives
\[
    \|z^j\|_{M,V}^2=\frac{j!(d-j)!}{(d+1)!},\qquad 0\leq j\leq d,
\]
while higher monomials have infinite norm. Angular integration therefore gives $\mathcal A_{M,V}^2=\mathcal P_d$. For $a=0$, Proposition~\ref{prop:radial-root-discrete-expansion} gives \eqref{eq:srue-root-functions} in this case.  For $a\neq0$, the orthogonality weight $w_{M,a}^{V}$ in Proposition~\ref{prop:radial-root-discrete-expansion} gives a Krawtchouk weight. Set $p=|a|^2/(1+|a|^2)$, then, by \cite[Tables~18.19.1 and~18.19.2]{DLMF},
\[
    \begin{aligned}
        w_{M,a}^{V}(j)&=(d+1)\binom dj|a|^{2j},\qquad p_s(j)=p^s(-d)_sK_s(j;p,d),\\
        h_{M,s}&=(d+1)(1+|a|^2)^d p^s(1-p)^s\frac{d!s!}{(d-s)!}.
    \end{aligned}
\]
By the symmetry $K_s(j;p,d)=K_j(s;p,d)$ and the generating function \cite[Eqs.~(18.20.6) and~(18.23.3)]{DLMF}, we have
\[
    \sum_{j=0}^d\binom djK_s(j;p,d)t^j =(1+t)^{d-s}\left(1-\frac{1-p}{p}t\right)^s.
\]
Taking $t=\overline a z$, we have $1-(1-p)t/p=-(z-a)/a$. Substitution in \eqref{eq:radial-root-discrete-expansion} then yields \eqref{eq:srue-root-functions}.
\end{proof}

For $M=N+|\gamma|+1$, we have $\pi_{N+|\gamma|}=I$ on $\mathcal A_{M,V}^2$. Thus \eqref{eq:root-projection-error} holds with $\rho=0$.

\begin{proof}[Proof of Theorem~\ref{thm:srue-free-energy}]
\phantomsection\label{proof:srue-free-energy}%
Set $M=N+|\gamma|+1$ and $\tau=1+|c|$. Then $Z_N^{\mathrm{Sr},\gamma}=Z_{M,N}^{V,\gamma}$ and $t=M/N=\tau+1/N$ stays in a compact subinterval of $(0,\infty)$ by compactness of $K$. Proposition~\ref{prop:srue-root-functions} gives $\mathcal A_{M,V}^2=\mathcal P_{M-2}=\mathcal P_{N+|\gamma|-1}$. The subharmonic function $P=V/2$ satisfies \eqref{eq:mass-weak-minorant} since $P(z)=\log|z|+O(|z|^{-2})$ as $|z|\to\infty$. By compactness of $K$ and \eqref{eq:srue-cap-conditions}, we can choose $\eta>0$ small enough such that, for every $c\in K$, the closed caps $\bar D^{\mathrm{Sr}}_{c_k+\tau\eta}(a_k)$ are pairwise disjoint and avoid $\infty$. Here we take $c_k+\tau\eta<\tau$ for all $k$. By \eqref{eq:srue-cap-map} their interiors are
\[
    U_{k,t,c}=\psi_{\mathbb S,a_k}\bigl(D(0,r_k(c))\bigr),\qquad r_k(c)=\sqrt{\frac{c_k/\tau+\eta}{1-c_k/\tau-\eta}},\qquad 1\leq k\leq m.
\]
In particular, $|a_k|r_k(c)<1$ on $K$, so we may fix $R_k>\max_{c\in K}r_k(c)$ with $|a_k|R_k<1$. For $|w|<R_k$, a direct computation gives
\begin{equation}\label{eq:srue-chart}
        V(\psi_{\mathbb S,a_k}(w))=V(a_k)+\log(1+|w|^2)-\log|1-\overline a_k w|^2,\qquad \Delta(V\circ\psi_{\mathbb S,a_k})(w)=\frac1{(1+|w|^2)^2},
\end{equation}
since the last term in the first identity is harmonic. Thus Assumption~\ref{ass:mass-condition}\,(ii) holds with $q_k(x)=(1+x)^{-2}$, so that $\mathfrak M_k(x)=x/(1+x)$. It follows that
\[
    \int_{U_{k,t,c}}\Delta V(z)dA(z)=\mathfrak M_k(r_k(c)^2) =c_k/\tau+\eta\geq\frac{c_k}t+\eta,\qquad 1\leq k\leq m,
\]
since $t\geq\tau$. Taking $R_{k,t,c}=r_k(c)$ in Theorem~\ref{thm:mass-weak-confinement}, we obtain from \eqref{eq:projected-root-determinant-bound} and \eqref{eq:mass-weak-gram} that
\[
    0\leq 1-\det\mathcal G_{M,N}^{V,\gamma} \leq |\log\det\mathcal G_{M,N}^{V,\gamma}| \leq C_K e^{-\kappa_K N}.
\]
By \eqref{eq:srue-root-functions},
\[
    \prod_{s=0}^{\gamma_k-1}h_{M,a_k,s} =\frac{1}{\Gamma(M)^{\gamma_k}} \frac{G(\gamma_k+1)G(M)}{G(M-\gamma_k)} (1+|a_k|^2)^{-\gamma_k(M-1-\gamma_k)}.
\]
By \eqref{eq:normal-matrix-moment} and \eqref{eq:main-exact-identity}, the unperturbed factor in $Z_{M,N}^{V,\gamma}$ is $Z_{M,N+|\gamma|}^V=Z_{M-1}^{\mathrm{Sr}}$. Dividing by $Z_N^{\mathrm{Sr}}$ and using \eqref{eq:srue-unperturbed-partition} gives \eqref{eq:srue-microscopic-free-energy} with $1+\vartheta_N(c)=\det\mathcal G_{M,N}^{V,\gamma}$.
\end{proof}

For SrUE, the binomial distribution takes the place of the Poisson distribution in \eqref{eq:examples-root-tail}. Set $M=N+|\gamma|+1$ and $\tau=1+|c|$. For $0<\mathfrak m<\tau$, let $X_{\mathfrak m}$ be a binomial random variable with parameters $M-1$ and $p=\mathfrak m/\tau$. With $z=\psi_{\mathbb S,a}(w)$ and $u=|w|^2/(1+|w|^2)$, the cap \eqref{eq:srue-cap-map} is given by $u\leq p$. By \eqref{eq:srue-root-functions} and the incomplete beta identity \cite[Eq.~(8.17.5)]{DLMF}, we obtain for $0\leq s,j\leq M-2$
\[
    \begin{aligned}
        \int_{\C\setminus\bar D_{\mathfrak m}^{\mathrm{Sr}}(a)} |\mathrm k^V_{M,a,s}|^2e^{-MV}\,dA&=\frac{(M-1)!}{s!(M-s-2)!} \int_p^1 u^s(1-u)^{M-s-2}\,du=\mathbb P(X_{\mathfrak m}\leq s),\\
        \frac{1}{\|z^j\|_{M,V}^2} \int_{\bar D_{\mathfrak m}^{\mathrm{Sr}}(0)}|z^j|^2e^{-MV}\,dA&=\frac{(M-1)!}{j!(M-j-2)!} \int_0^p u^j(1-u)^{M-j-2}\,du=\mathbb P(X_{\mathfrak m}>j).
    \end{aligned}
\]
The mean is $(M-1)p=N\mathfrak m$. For the caps in the proof of Theorem~\ref{thm:srue-free-energy}, $\mathfrak m=c_k+\tau\eta$, so the mean exceeds $\gamma_k$ by $(M-1)\eta$. For $s<\gamma_k$, Hoeffding's inequality \cite{Hoeffding63} then gives $\mathbb P(X_{\mathfrak m}\leq s)\leq e^{-2(M-1)\eta^2}$.

\subsection{TrUE}\label{sec:tue}

For TrUE we consider holomorphic functions on $\mathbb D$ and integrate over $\mathbb D$ in \eqref{eq:general-inner-product}. The monomials form an orthogonal basis for the weight $(1-|z|^2)^\alpha$, $\alpha>-1$, and Proposition \ref{prop:radial-root-discrete-expansion} still applies with $d=\infty$ and $\C$ replaced by $\mathbb D$.

\begin{prop}\label{prop:tue-root-functions}
Let $M>0$, $\alpha>-1$ and $V(z)=-\frac{\alpha}{M}\log(1-|z|^2)$ on $\mathbb D$. For $a\in\mathbb D$ and $s\in\N$,
\begin{equation}\label{eq:tue-root-functions}
    \mathrm k_{M,a,s}^V(z) =\frac{(z-a)^s}{\sqrt{h_{M,a,s}}} \left(\frac{1-|a|^2}{1-\overline a z}\right)^{\alpha+s+2},\qquad h_{M,a,s} =\frac{s!\Gamma(\alpha+1)}{\Gamma(\alpha+s+2)} (1-|a|^2)^{\alpha+2s+2}.
\end{equation}
We choose the branch of the power in \eqref{eq:tue-root-functions} that equals one at $z=a$.
\end{prop}
\begin{proof}
The beta integral gives
\[
    \|z^j\|_{M,V}^2=\frac{j!\Gamma(\alpha+1)}{\Gamma(j+\alpha+2)}.
\]
For $a=0$, Proposition~\ref{prop:radial-root-discrete-expansion} gives \eqref{eq:tue-root-functions}. For $a\neq0$, the orthogonality weight $w_{M,a}^{V}$ in Proposition~\ref{prop:radial-root-discrete-expansion} is a Meixner weight. Set $p=|a|^2$ and $\beta=\alpha+2$, then, by \cite[Tables~18.19.1 and~18.19.2]{DLMF},
\[
    \begin{aligned}
        w_{M,a}^{V}(j)=(\alpha+1)\frac{(\beta)_jp^j}{j!},\qquad p_s(j)=\frac{(\beta)_s}{(1-p^{-1})^s}M_s(j;\beta,p),\qquad h_{M,s}=(\alpha+1) \frac{(\beta)_ss!p^s}{(1-p)^{\beta+2s}}.
    \end{aligned}
\]
By the symmetry $M_s(j;\beta,p)=M_j(s;\beta,p)$ and the generating function \cite[Eqs.~(18.20.7) and~(18.23.4)]{DLMF}, we have
\[
    \sum_{j=0}^\infty\frac{(\beta)_j}{j!}M_s(j;\beta,p)t^j =(1-t/p)^s(1-t)^{-\beta-s},\qquad |t|<1.
\]
Taking $t=\overline a z$, we have $|t|<1$ and $(1-t/p)/(1-p^{-1})=\overline a(z-a)/(1-p)$. Substitution in \eqref{eq:radial-root-discrete-expansion} then yields \eqref{eq:tue-root-functions}.
\end{proof}
\begin{proof}[Proof of Theorem~\ref{thm:tue-free-energy}]
\phantomsection\label{proof:tue-free-energy}%
Set $M=tN-1$, $\lambda=M/N=t-1/N$ and $\tau=1+|c|$. For $V(z)=-\log(1-|z|^2)$ on $\mathbb D$ and $V=\infty$ elsewhere, we have $Z_{tN,N}^{\mathrm{Tr},\gamma}=Z_{M,N}^{V,\gamma}$. We verify the hypotheses of Theorem~\ref{thm:mass-weak-confinement} with $M/N=\lambda$, which belongs to $I=[t/2,t]$ for all sufficiently large $N$. Since $e^{-MV}=(1-|z|^2)^M$ is bounded on $\mathbb D$, all polynomials belong to $\mathcal A_{M,V}^2$. Take $0<\varrho<1$ such that $\varrho^2/(1-\varrho^2)=\tau/\lambda$ and define
\[
    P(z)=
    \begin{cases}
        \dfrac{V(z)}2,&|z|\leq\varrho,\\[8pt]
        \dfrac{V(\varrho)}2+\dfrac{\tau}{\lambda}\log\dfrac{|z|}\varrho,&|z|>\varrho.
    \end{cases}
\]
For $r=|z|<1$, $r\mapsto r\,\partial_r(V/2)=r^2/(1-r^2)$ is increasing. Thus $r\,\partial_r P$ increases continuously from $0$ to $\tau/\lambda$ on $[0,\varrho]$ and is constant thereafter. It follows that $P$ is $C^1$ and subharmonic on $\C$ and that $P\leq V/2$. Moreover, $P(z)=\frac{N+|\gamma|}{M}\log|z|+O(1)$ as $|z|\to\infty$. Since $\varrho^2=\tau/(\lambda+\tau)\geq\tau/(t+\tau)$, we have $P=V/2$ on $D_\tau^{\mathrm{Tr}}(0)$.

By \eqref{eq:tue-disc-conditions} and compactness of $K$, there exists $\eta>0$ such that the discs
\[
    U_{k,c}=D_{c_k+2t\eta}^{\mathrm{Tr}}(a_k)=\psi_{\mathbb H,a_k}(D(0,R_{k,c})),\qquad R_{k,c}=\sqrt{\frac{c_k+2t\eta}{t+c_k+2t\eta}},\qquad 1\leq k\leq m,
\]
have pairwise disjoint closures contained in $D_\tau^{\mathrm{Tr}}(0)$ for every $c\in K$. In particular, \eqref{eq:mass-weak-minorant} holds with $U_{k,\lambda,c}=U_{k,c}$. Since $\Delta V\,dA=d\nu^{\mathrm{Tr}}/t$ on $\mathbb D$, the mass condition in Theorem~\ref{thm:mass-weak-confinement} now reduces to $c_k/\lambda\leq c_k/t+\eta$.

For each $k$, choose $R_k$ such that $\max_{c\in K}R_{k,c}<R_k<1$. Since $1-|\psi_{\mathbb H,a_k}(w)|^2=(1-|a_k|^2)(1-|w|^2)/|1+\overline a_k w|^2$, we have
\begin{equation}\label{eq:tue-chart}
    \begin{aligned}
        V(\psi_{\mathbb H,a_k}(w))&=V(a_k)-\log(1-|w|^2)+\log|1+\overline a_k w|^2, \\
        \Delta(V\circ\psi_{\mathbb H,a_k})(w)&=\frac1{(1-|w|^2)^2},\qquad |w|<R_k,
    \end{aligned}
\end{equation}
where the last term in the first identity is harmonic. Thus Assumption~\ref{ass:mass-condition}\,(ii) holds with $q_k(x)=(1-x)^{-2}$, so that $\mathfrak M_k(x)=x/(1-x)$. For $c\in K$ we have $c_k/\lambda-c_k/t=c_k/[t(tN-1)]=O_{t,K}(N^{-1})$. Thus $c_k/\lambda\leq c_k/t+\eta$ for all $k$ once $N$ is sufficiently large. By \eqref{eq:tue-chart} and a change of variables,
\begin{equation}\label{eq:tue-disc-mass}
    \int_{U_{k,c}}\Delta V(z)dA(z) =\int_0^{R_{k,c}^2}\frac{dx}{(1-x)^2} =\frac{R_{k,c}^2}{1-R_{k,c}^2} =\frac{c_k}t+2\eta\geq\frac{c_k}{\lambda}+\eta.
\end{equation}

The proof of \eqref{eq:main-exact-identity} applies to the weighted space of holomorphic functions on $\mathbb D$. The local estimates in Theorem~\ref{thm:mass-weak-confinement} take place inside $\mathbb D$. In Proposition~\ref{prop:mass-competitor}, we still solve the $\bar\partial$-equation on $\C$, since $P$ is subharmonic there. The bound for the solution in the weight $e^{-MV}$ only involves integration over $\mathbb D$. By \eqref{eq:tue-disc-mass} the theorem therefore applies with $R_{k,\lambda,c}=R_{k,c}$. By \eqref{eq:general-unperturbed-partition} and the beta integral,
\[
    \frac{Z^V_{M,N+|\gamma|}}{Z^V_{M,N}} =\prod_{j=N}^{N+|\gamma|-1} \frac{j!\Gamma(tN)}{\Gamma(tN+j+1)}.
\]
The factors $\Gamma(tN)$ combine with the squared norms in \eqref{eq:tue-root-functions} for $\alpha=M$ to give
\[
    \prod_{s=0}^{\gamma_k-1}\frac{\Gamma(tN)}{h_{M,a_k,s}} =\frac{G(tN+\gamma_k+1)}{G(tN+1)G(\gamma_k+1)} (1-|a_k|^2)^{-\gamma_k(tN+\gamma_k)}.
\]
Substitution in \eqref{eq:main-exact-identity} gives \eqref{eq:tue-microscopic-free-energy} with $1+\vartheta_N(c)=\det\mathcal G_{M,N}^{V,\gamma}$. The estimate on $\vartheta_N(c)$ follows from \eqref{eq:mass-weak-gram}, as for SrUE.
\end{proof}

For TrUE, the corresponding distribution is the negative binomial distribution. Set $M=tN-1$. For $\mathfrak m>0$, let $X_{\mathfrak m}$ have probability mass function
\[
    \mathbb P(X_{\mathfrak m}=i)=\frac{(tN)_i}{i!}p^i(1-p)^{tN}, \qquad i\in\N,\qquad p=\frac{\mathfrak m}{t+\mathfrak m}.
\]
With $z=\psi_{\mathbb H,a}(w)$ and $u=|w|^2$, the disc $D_{\mathfrak m}^{\mathrm{Tr}}(a)$ is given by $u<p$. By \eqref{eq:tue-root-functions} and the incomplete beta identity \cite[Eq.~(8.17.24)]{DLMF}, the analogues of \eqref{eq:examples-root-tail} and \eqref{eq:examples-monomial-tail} for $s,j\in\N$ are
\[
    \begin{aligned}
        \int_{\mathbb D\setminus D^{\mathrm{Tr}}_{\mathfrak m}(a)} |\mathrm k^V_{M,a,s}|^2e^{-MV}\,dA&=\frac{(tN)_{s+1}}{s!} \int_p^1 u^s(1-u)^{tN-1}\,du=\mathbb P(X_{\mathfrak m}\leq s),\\
        \frac{1}{\|z^j\|_{M,V}^2} \int_{D_{\mathfrak m}^{\mathrm{Tr}}(0)}|z^j|^2e^{-MV}\,dA&=\frac{(tN)_{j+1}}{j!} \int_0^p u^j(1-u)^{tN-1}\,du=\mathbb P(X_{\mathfrak m}>j).
    \end{aligned}
\]
The mean is $tNp/(1-p)=N\mathfrak m$. For the discs in the proof of Theorem~\ref{thm:tue-free-energy}, $\mathfrak m=c_k+2t\eta$, so the mean exceeds $\gamma_k$ by $2t\eta N$. Thus the tail is exponentially small for $s<\gamma_k$, uniformly for $c\in K$.

\section*{Acknowledgments}

T.~W.~was supported by the Knut and Alice Wallenberg Foundation through grant KAW 2023.0216. The first steps towards the present work were taken during the research program \textit{Integrable Systems and Random Matrix Theory} at Great Bay University (Dongguan, China) in January 2026. We thank the organizers for their hospitality and the excellent working conditions. We are grateful to Eui Yoo for several helpful discussions regarding his forthcoming work \cite{Byun-Hedenmalm-Wennman-Yoo} with Byun, Hedenmalm and Wennman on free energy expansions and for referring us to the work \cite{Hedenmalm-Wennman20} on root functions. We also thank Sung-Soo Byun for highlighting \cite[Rem. 8]{Byun-Seo-Yang25} and Ahmet Keles for explaining his recent work \cite{KelesLambert26} with Lambert on Fisher--Hartwig asymptotics for the spherical ensemble. We acknowledge the use of GPT-6 Astra as an auxiliary tool to discuss the viability of some of our ideas, assist with certain technical steps in the proofs of Propositions~\ref{prop:mass-competitor}~and~\ref{prop:conformal-norm-expansion}, and to identify relevant references that allowed us to shorten our arguments. In particular, its suggestion to use Proposition~\ref{prop:hormander} instead of the usual form of H\"ormander's estimate \cite{Hormander65} led to a simplification of our original proof of Proposition~\ref{prop:mass-competitor}. All AI-assisted arguments were carefully verified and substantially revised.

\end{document}